\documentclass[svgnames, 12pt]{amsart}
\usepackage[english]{babel}
\usepackage[utf8]{inputenc}

\usepackage[margin=3cm]{geometry}

\usepackage[colorlinks=true, pdfstartview=FitV, linkcolor=black, citecolor=black, urlcolor=black]{hyperref}
\usepackage[nameinlink]{cleveref}

\usepackage{amssymb, amsfonts, amsmath, amsthm, amscd, amsxtra, latexsym, mathabx, mathtools, enumitem, mathrsfs}
\usepackage{tikz}\usetikzlibrary{cd}
\usepackage{epigraph}

\theoremstyle{plain}
\newtheorem{thm}{Theorem}[section] 
\newtheorem{lem}[thm]{Lemma} 
\AddToHook{env/lem/begin}{\crefalias{thm}{lem}}

\AddToHook{env/claim/begin}{\crefalias{thm}{claim}}

\newtheorem{prop}[thm]{Proposition}
\AddToHook{env/prop/begin}{\crefalias{thm}{prop}}
\newtheorem{cor}[thm]{Corollary}
\AddToHook{env/cor/begin}{\crefalias{thm}{cor}}

\newtheorem{thmintro}{Theorem}

\AddToHook{env/corintro/begin}{\crefalias{thmintro}{corintro}}

\AddToHook{env/questintro/begin}{\crefalias{thmintro}{questintro}}

\AddToHook{env/remintro/begin}{\crefalias{thmintro}{remintro}}

\theoremstyle{definition}
\newtheorem{defn}[thm]{Definition}
\AddToHook{env/defn/begin}{\crefalias{thm}{defn}}

\AddToHook{env/notation/begin}{\crefalias{thm}{notation}}
\newtheorem{rem}[thm]{Remark}
\AddToHook{env/rem/begin}{\crefalias{thm}{rem}}
\newtheorem{ex}[thm]{Example}
\AddToHook{env/ex/begin}{\crefalias{thm}{ex}}

\AddToHook{env/construction/begin}{\crefalias{thm}{construction}}

\DeclareMathOperator{\op}{op}
\DeclareMathOperator{\id}{Id}
\DeclareMathOperator{\ima}{Im}

\DeclareMathOperator{\dom}{dom}

\usepackage{xtab}
\usepackage{xr-hyper}
\usepackage{cleveref}
\usepackage[backend=biber,style=Lawson,sorting=nty]{biblatex}
\newcommand{\mt}{\wedge}
\newcommand{\ats}{\mathscr{U}}
\newcommand{\df}{\coloneqq}

\newcommand{\catname}[1]{\mbox{\normalfont\bfseries #1}}
\newcommand{\catnamed}[2]{\ensuremath{#1}\text{-}\catname{#2}}
    
\newcounter{fcomments}

\title[Pseudogroup sheaves]{Actions of pseudogroups and actions of their étale groupoids}

\author[F. Tesolin]{Francesco Tesolin}
    \address{(Francesco Tesolin) Maxwell Institute and Department of Mathematics, Heriot-Watt University, Edinburgh, UK}
    \email{ft2021@hw.ac.uk}

\begin{document}
\begin{abstract} 
	For a fixed pseudogroup $S$ we define a functor from the category of sheaves over $S$ 
	to the category of étale spaces over the corresponding étale groupoid $G(S)$. We prove that
	this functor is a left adjoint and that it is an equivalence when $S$ is spatial.
	We deduce equivalences between various categories of modules of both inverse semigroups
	and étale groupoids.
\end{abstract}
\maketitle

\small



\section*{Introduction}
\noindent
Non-commutative Stone duality refers to the many generalisations 
\cite{resende2007etale, LawsonStone2010, LawsonLenzPseudo, KudLawFrame2017, GarnerDual} of the classical Stone duality between 
Boolean algebras and Stone spaces \cite{Stone1936}. The starting point of this paper is the adjunction of Lawson and 
Lenz \cite[Theorem 2.22]{LawsonLenzPseudo} that the functor $G$ sending each pseudogroup to its étale groupoid of completely prime
filters is right adjoint to the functor $B$ sending each étale groupoid to its pseudogroup of open local bisections.
Our main result is an extension of this adjunction,
incorporating the notions of modules for both pseudogroups and étale groupoids. 

Actions of groupoids have become increasingly important, for example in defining morphisms between groupoids and in 
computing groupoid homology \cite{Miller2023}. In this paper we define the algebraic analogue of groupoid étale spaces (groupoid sheaves)
\cite{crainic1999homologytheoryetalegroupoids} as pseudogroup sheaf actions, introduced as pseudogroup modules in \cite{lawson2021morita}.
These objects are a subclass of the supported actions (étale actions) of an inverse semigroup, which were introduced in
\cite{steinberg2009strong} to study the inverse semigroup analogue of Morita equivalence for groupoids.
Following this, in \cite{resende2012groupoid}, it was shown that there is in fact an equivalence of categories between
the category of étale spaces, over a fixed localic étale groupoid, and the category of sheaves over the corresponding quantale. 
In this paper we concentrate instead on topological étale groupoids and their corresponding pseudogroups, with our methods following
from \cite{LawsonLenzPseudo}.

Defining the categories at hand: for a fixed pseudogroup $S$ and a fixed étale groupoid $G$ we define the categories
\catnamed{S}{sheaf} of all sheaf actions of $S$, and \catnamed{G}{espace} of all
étale spaces of $G$. Our main result, \Cref{intro: ad}, gives a connection between these categories.

\begin{thmintro} \label{intro: ad}
	\quad 
	\begin{enumerate}
		\item Let $S$ be a pseudogroup. There is a left adjoint functor $\mathcal{F}\colon \catnamed{S}{sheaf} \to  
			\catnamed{G(S)}{espace}$.
		\item Let $G$ be an étale groupoid. There exists right adjoint a functor $\mathcal{B}\colon \catnamed{G}{espace}
			\to \catnamed{B(G)}{sheaf}$.
	\end{enumerate}

\end{thmintro}

Note that $ \mathcal{F} $ and $\mathcal{B}$ are not the left and right adjoint of each other since they go between different categories, however we prove that they are almost adjoint to each other, see Sections \ref{section: F left adjoint} and \ref{section: B right adjoin}. As in \cite{LawsonLenzPseudo}, we prove that if $S$ is spatial
(respectively $G$ is sober) then $ \mathcal{F}$ (respectively $\mathcal{B}$)
is an equivalence of categories. Therefore, 
\Cref{intro: ad} can be viewed as the non-commutative analogue of the well-known adjoint equivalence
between the category of sheaves and the category of étale spaces over a fixed space \cite[Sec. 2]{sheaves},
which in \cite{Boolsets} was specialised to a duality between a class of supported actions on a Boolean
algebra and the category étale spaces over a Stone space.
We also specialise our result to the case of distributive inverse semigroups, defining their relative notion of module to be \emph{compact
sheaf actions}. 
In order to apply \Cref{intro: ad} in the distributive case, we follow 
\cite{LawsonLenzPseudo} in which the functor $I$ is defined, completing each distributive inverse semigroup
to a pseudogroup. In fact, $I$ induces an equivalence between the category of distributive inverse semigroups and
the category of \emph{coherent} pseudogroups, a full subcategory of the pseudogroups \cite[Prop. 3.7]{LawsonLenzPseudo}.
We extend this result to sheaves to obtain the following equivalences:
\begin{thmintro}
	Let $T$ be a  distributive inverse semigroup. Then, the following categories are all equivalent:
	\begin{enumerate}
		\item   \catnamed{T}{Ksheaf}, the category of all compact sheaf actions of $T$
		\item  \catnamed{I(T)}{sheaf}, where $I(T)$ is the pseudogroup of additive ideals.
		\item  \catnamed{G(I(T))}{espace}
		\item  \catnamed{G_{P}(T)}{espace}, where $G_{P}(T)$ is groupoid of all prime filters.
	\end{enumerate}

\end{thmintro}

Since coherent pseudogroups are spatial \cite[Prop. 3.12]{LawsonLenzPseudo},
the category of \emph{coherent étale groupoids} is defined to be exactly those étale groupoids which form an equivalence
with the coherent pseudogroups. We then obtain the following equivalences:

\begin{thmintro}
	Let $G$ be a coherent  étale groupoid. Then, the following categories are equivalent.
	\begin{enumerate}
		\item 
			\catnamed{G}{espace}
		\item 
			\catnamed{B(G)}{sheaf}
		\item 
			\catnamed{KB(G)}{Ksheaf}, where $KB(G)$ is the inverse semigroup of all compact open local bisections.
	\end{enumerate}
\end{thmintro}

The paper is organised as follows:
In \Cref{section: LawLenz}, we recall the construction of the adjunction between étale groupoids and pseudogroups from \cite{LawsonLenzPseudo}. 
In \Cref{section: pseudo mod}, we recall the definition of pseudogroup sheaf action from \cite{lawson2021morita}, and prove that 
these objects can be equivalently defined with many less axioms. In \Cref{section: groupoid spaces}, we recall the definition
of groupoid étale spaces. In Sections \ref{section: F functor} and \ref{section: B functor}, 
we construct the functors $ \mathcal{F}$ and $\mathcal{B}$ 
respectively.
In \Cref{section: F left adjoint}, we prove that $\mathcal{F}$ is a left adjoint and in \Cref{section: B right adjoin}, we prove
that $\mathcal{B}$ is a right adjoint. In \Cref{section: equivalence}, we show for which pseudogroups $S$ 
and étale groupoids $G$ are the functors $\mathcal{F}$ and $\mathcal{B}$ an equivalence of categories. 
In \Cref{section: coherent}, we describe the case for distributive inverse semigroups and coherent étale groupoids.

\section{The adjunction of Lawson and Lenz} \label{section: LawLenz}

We start by describing the adjunction between pseudogroups and étale groupoids described in \cite{LawsonLenzPseudo}.

A \emph{local homeomorphism} is a continuous map $\alpha\colon X \to Y$ such that for each $x \in X$ there exists
an open neighbourhood of $x$, denoted by $U_{x}$, such that $\alpha|_{U_{x}}\colon U_{x}\to \alpha(U_{x})$ is a 
homeomorphism. A local homeomorphism is necessarily an open map \cite[Chap. 2.3]{tennison1975sheaf}.
The following fact will be very important later:

\begin{lem}[{\cite[Lemma 2.8]{antunes2021bicategory}}]\label{lem: pullback}
	The pullback of a local homeomorphism is a local homeomorphism.
\end{lem}

Let us now recall some facts about the local sections of a local homeomorphism. Any proof is given for completeness.
For a continuous map $\alpha\colon X \to Y$ an \emph{(open) local section} of $\alpha$ is a continuous map
$s\colon U \to X$ where $U$ is an open subset of $Y$ and $\alpha s = \id_{U}$.

\begin{lem}[{\cite[Chap. 2.3]{tennison1975sheaf}}] \label{lem: tennison}
	Let $\alpha\colon X \to Y $ be a local homeomorphism. Then, for any local section $s\colon U \to X$ of $\alpha$, the image
	$s(U) $ is an open subset of $X$. Moreover, the collection of all sets of this form give a basis
	for the topology on $X$.
\end{lem}

\begin{lem}[{\cite[Sec. 2.3]{tennison1975sheaf}}] \label{lem: homeo triangle}
	If the following commutative diagram of continuous maps is such that $p$ and $q$ are local homeomorphisms
	then $\alpha $ is a local homeomorphism,
	\[
		\begin{tikzcd}
			E \ar[rr, "\alpha"] \ar[dr, "p"'] & & E' \ar[dl, "q"] \\
			  & X & 
		\end{tikzcd}
	.\]
\end{lem}

\begin{lem} \label{lem: image injective}
	Let $\alpha\colon X \to Y$ be a continuous map and $s\colon V \to X$ a local section of $\alpha$. Then,
	$\alpha $ is injective on $s(V)$.
\end{lem}

\begin{proof}
	Let $x,x' \in s(V)$ such that $\alpha(x) = \alpha(x')$.  Then, $x = s(y), x' = s(y')$ for some $y,y' \in V$ and
	\[
		y = \alpha s(y) = \alpha s(y') = y'
	.\]
	Therefore, $x = x'$.
\end{proof}

We now show that the local sections of a local homeomorphism $\alpha\colon X \to Y$ can be identified with the 
open sets of $X$ on which $\alpha$ is injective.

\begin{lem} \label{lem: local section definition}
	Let $\alpha\colon X \to Y $ be a local homeomorphism. The local sections of $\alpha $ are in bijection with
	the open sets of $X$ on which $\alpha $ is injective.
\end{lem}

\begin{proof}
	By \Cref{lem: image injective} and \Cref{lem: tennison} every local section $s\colon V \to X$ can be identified with
	$s(V)$. Let us show that this mapping is injective.
	Let $s\colon V \to X$ and $t\colon W \to X$ be local sections of $\alpha$ such that $s(V) = t(W)$.
	We claim that $V = W$. Let $y \in V$. Then $s(y) = t(y')$ for some $y' \in W$. Hence,
	$y = \alpha s(y) = \alpha t(y') = y' \in W$. This implies $V \subseteq W $. By a symmetric argument 
	it follows that $V = W$.

	Let $y \in V = W$. Note that $t(y) \in s(V)$ by assumption.
	Since $\alpha|_{s(V)}$ is injective and 
	 $\alpha s(y) = y = \alpha t(y)$ then $s(y) = t(y)$.
	 We have shown that each local section is characterised by its image. To finish the proof we must show that
	 for each open set $V$ of $X$ on which $\alpha$ is injective there exists a continuous local section with image 
	 $V$.
	 Let $V$ be such an open set, then by injectivity  there exists a, not necessarily continuous,
	 local section $s\colon \alpha(V) \to X$ defined by $s \alpha(x) = x$ for all $x \in V$.
	 Note that for all $U$ open in $X$ $s^{-1}(U) = \alpha(U) \cap \alpha(V)$ and since $\alpha $ is an open map then $s$ is continuous.
\end{proof}

From now on, we will also refer to
the \emph{local sections} of $\alpha\colon X \to Y $ as those open sets of $X$ on which $\alpha$ is injective.

An \emph{étale groupoid} is a topological groupoid such that the domain map is a local homeomorphism.
An \emph{(open) local bisection}  of an étale groupoid is an open set which is local section of both the domain and range maps.
A continuous functor $\gamma\colon G \to H$ between étale groupoids is said to be \emph{covering} if it satisfies 
two conditions: if $g, g' \in G$ are such that 
$\mathbf{d}(g) = \mathbf{d}(g')$ and $\gamma(g) = \gamma(g')$ then $g = g'$, which we call \emph{local injectivity},
and if $\gamma(e) = \mathbf{d}(h)$ where $e $ is an identity then there exists $g \in G$ such that
$\mathbf{d}(g) = e$ and $\gamma(g) = h$, which we call \emph{local surjectivity}.

\begin{defn}
	Define the category $\mathbf{Etale}$ to have as objects étale groupoids and as morphisms continuous covering functors.
\end{defn}

We now define the category of pseudogroups.
We refer to Lawson's work for background on inverse semigroups \cite{LawsonSecondEdition}.
A pair of elements $s,t$ in an inverse semigroup $S$ are said to be \emph{compatible} if $st^{-1}$ and
$s^{-1}t$ are idempotent.
Recall that for a partially ordered set $P$ with minimum element $0$,
a subset $D \subseteq P$ is said to be \emph{downward-directed} if for all $x,y \in D$ there exists $z \in D$ such that
$z \leq x,y$.
A \emph{filter} of $P$ is a subset $F \subseteq P$ which is non-empty,
upward-closed, proper ($0 \not\in F$ ), and downward-directed.
A filter $F$ is \emph{completely prime} if for any join of elements $\bigvee_{i \in  I} x_{i} \in F$ there is at least
one $x_{k }\in F$ for some $k \in I$.
For a subset of a poset  $Q \subseteq P$, we denote its upward closure in $P$ by $Q^{\uparrow}$.
A \emph{frame} is a poset with all finite meets and all joins, and satisfying the infinite distributive law.
A \emph{pseudogroup} is an inverse monoid with all finite compatible meets and all compatible joins, in which composition distributes over compatible joins. 
Hence, the idempotents of a pseudogroup form a frame. A \emph{pseudogroup morphism}
is a monoid homomorphism that preserves arbitrary compatible joins. A homomorphism that preserves the meet operation is called
a \emph{$\mt $-homomorphism}. A pseudogroup morphism $\theta\colon S \to T$
is called \emph{callitic} if it is a $\mt$-homomorphism and
for each completely prime filter $F$ in $T$, we have that $F \cap \ima \theta \neq \emptyset$. 

\begin{ex}
	Let $X$ be a topological space. An important example of a pseudogroup is, $\mathcal{I}(X)$, the set
	of all partial homeomorphisms on $X$. That is, functions $f\colon U \to V$ where 
	$U$ and $V$ are open sets of $X$ and $f$ is a homeomorphism. Composition is the usual partial function composition.
	The frame of idempotents $E(\mathcal{I}(X)) = \{\id_{U} : U \in \Omega(X)\}$ can be identified 
	with the open sets of $X$, denoted $\Omega(X)$.
\end{ex}

\begin{defn}
	The category $\mathbf{PG}$ has as objects all pseudogroups and as morphisms callitic maps between them.
\end{defn}

For a pseudogroup $S$, we denote by $G(S)$ the space of all completely prime filters of $S$, with topology given by
the basic open sets $\ats_{s} = \{ F \in G(S) : s \in F\}$ for all $s \in S$.
A completely prime filter of a pseudogroup $S$ is called \emph{idempotent} if it contains an idempotent, and the subspace
of all idempotent completely prime filters is denoted by $G_0(S) \subseteq G(S)$.
For $F_1,F_2 \in G(S)$ define the set $F_1F_2$ to be $\{ xy: x \in F_1, y \in F_2\}^{\uparrow}$.

\begin{prop}[{\cite[Prop. 2.8]{LawsonLenzPseudo}}]
	Let $S$ be a pseudogroup. Then, $G(S)$ is an étale groupoid with structure maps $\mathbf{d}, \mathbf{r}\colon G(S) \to G_0(S)$ defined by
	$\mathbf{d}(F) = F^{-1}F$ and $\mathbf{r}(F) = FF^{-1}$, and multiplication given by $F_1F_2$ whenever $\mathbf{d}(F_1) = \mathbf{r}(F_2)$.
\end{prop}

For an étale groupoid $G$, denote the set of all open local bisections of $G$ by $B(G)$.

\begin{prop}[{\cite[Prop. 2.1]{LawsonLenzPseudo}}]
	Let $G$ be an étale groupoid. Then, $B(G)$ is a pseudogroup with composition given by $UV = \{uv: \mathbf{d}(u) = \mathbf{r}(v)\}$. Moreover, the idempotents of $B(G)$ are the open sets of $G_0$.
\end{prop}

For an étale groupoid $G$, denote by $\mathcal{N}_{g}$ the set of all open local bisections containing the element $g \in G$.
Then, the following theorem is a generalisation of the well-known adjunction between the category of
topological spaces and the category of frames found in \cite{johnstone1982stone}.

\begin{thm}[{\cite[Theorem 2.22]{LawsonLenzPseudo}}] \label{thm: LawLenz}
	The functor $G\colon \catname{PG}^{\op} \to \catname{Etale}$ is right adjoint to the functor
	$B\colon \catname{Etale} \to  \catname{PG}^{\op}$.
Furthermore, the unit of the adjunction is $\mathcal{N}\colon G \to G(B(G)) $, defined by
$g \mapsto \mathcal{N}_{g}$, and the counit is $\ats\colon S \to BG(S)$, defined by $s \mapsto \ats_{s}$.
\end{thm}

\section{Pseudogroup sheaves} \label{section: pseudo mod}

In this section, we recall from \cite{lawson2021morita}, the notion of module for pseudogroups. Moreover, we show that far fewer defining properties 
are necessary then was given in \cite{lawson2021morita}, and rename these objects \emph{pseudogroup sheaves}. We describe how 
pseudogroup sheaves are sheaves with respect to a particular Grothendieck topology.

First introduced in \cite{steinberg2009strong, funk2010universal}
a \emph{supported action}\footnote{Also known as an étale action.} of an inverse semigroup 
$S$ is a set $X$, a map $p\colon X \to E(S)$ (called the support), and a map $X \times S \to X$ (called the action), denoted by
$(x,s) \mapsto x \cdot s$, such that:
\begin{enumerate}
	\item 
	$(x \cdot s) \cdot t = x \cdot st$
	\item 
	$x \cdot p(x) = x$
	\item 
	$p(x \cdot s) = s^{-1}p(x)s$
\end{enumerate}
We denote a supported action of $S$ by the pair $(X,p)$.
Recall from \cite{steinberg2009strong}, that every supported action $(X,p)$ has a natural partial order
defined by $x \leq y$ if $x = y \cdot p(x)$. 

\begin{prop}[{\cite[Proposition 3.2]{steinberg2009strong}}] \label{steinlem}
	Let $S$ be an inverse semigroup with supported action $(X,p)$.
	The following are equivalent:
	    \begin{enumerate}
		\item $x = y \cdot p(x)$
		\item $x = y \cdot e$  for some $e\in E$ 
	    \end{enumerate}
	    Moreover, the natural partial order
	    $\leq$ is compatible with the action of $S$, and $p$ is order preserving.
\end{prop}

\begin{defn}
	Let $S$ be an inverse semigroup. Define the category \catnamed{S}{act} to have objects all supported actions of $S$, and morphisms
	$\alpha\colon (X,p) \to  (Y,q)$
	those functions $\alpha\colon X \to  Y$ satisfying:
	\begin{enumerate}[label=(SM\arabic*)]
		\item $q \alpha = p$ 
		\item $\alpha(x \cdot s) = \alpha(x) \cdot s$.
	\end{enumerate}
\end{defn}
Note that the category \catnamed{S}{act} was called the \emph{classifying topos of $S$} in \cite{funk2010universal}.

We define the compatibility relation on a supported action $(X,p)$ as in \cite[p.\ 722]{lawson2021morita}. We say
$x, y \in X$ are \emph{(right)
compatible} if 
\[
	x \cdot p(y) = y \cdot p(x)
.\]

\begin{lem}[{\cite[Lemma 3.4]{steinberg2009strong}}] \label{lem: compa}
	Let $(X,p)$ be a supported action. Then, if $x,y \in X$ have a common upper bound then they are right compatible. Moreover,
	if $x$ and $y$ are right compatible then  
	\[
		x \mt y = x \cdot p(y) = y \cdot p(x)
	.\] 
\end{lem}

The following result was told to me by Mark Lawson in a private communication.
\begin{lem}
	Let $x,y \in X$. Then, $x$ and $y$ are right compatible if and only if  the meet $x \wedge y$ exists and $p(x \mt y) = p(x) p(y)
	.$
\end{lem}
\begin{proof}
	One implication is immediate from \Cref{lem: compa}. Suppose that the meet $x \wedge y$ exists and $p(x \wedge y) = p(x)p(y)$.
	Then, by definition of partial order and since $x \wedge y \leq x,y$ \[
		x \cdot p(y) = x \cdot p(x)p(y) = x \cdot p(x \wedge y) = x \wedge y
		= y \cdot p(x \wedge y) = y \cdot p(x)
	.\]
	Hence, $x$ and $y$ are right compatible.
\end{proof}

\begin{lem} \label{lem: meet p}
Let $S$ be an inverse semigroup with supported action $(X,p)$.
Then, for $s$ and $t$ compatible in $S$ and $x \in X$ 
	\[
		s^{-1}p(x)t = p(x \cdot (s \mt t))
	.\]
\end{lem}

\begin{proof}
	We use the elementary fact, as can be seen in \cite{LawsonSecondEdition}, that if $s$ and $t$ are compatible then $s \mt t = ss^{-1}t = tt^{-1}s$.
	\begin{align*}
		s^{-1}p(x)t &= s^{-1}ss^{-1}p(x)tt^{-1}t \\
	&	= s^{-1}tt^{-1}p(x)ss^{-1}t \\
			    &= ( s \mt t)^{-1}p(x)(s \mt t) \\
			    &= p(x \cdot s \mt t).
	\end{align*}
\end{proof}

\begin{lem}[Properties of morphisms] \label{lem: morphism properties}
	Let $\alpha\colon (X,p) \to (Y,q)$ be a morphism of $S$-sheaves. Then,
	\begin{enumerate}
		\item 
		$\alpha $ is order-preserving.
		\item 
		$\alpha $ sends pairwise compatible elements to pairwise compatible elements.
		\item 
		$\alpha$
		preserves binary compatible meets.
	\end{enumerate}
\end{lem}
\begin{proof}
	To prove order-preserving, suppose $x \leq y$. So by definition  $x = y \cdot p(x)$ and hence
	$\alpha(x) = \alpha(y) \cdot p(x) = \alpha(y) \cdot q \alpha(x)$. Therefore, $\alpha(x) \leq \alpha(y)$.

	To prove that compatibility is preserved suppose $x,y $ are compatible. Then,
	\[
		\alpha(x) \cdot q \alpha(y) = \alpha(x) \cdot p(y) = \alpha(x \cdot p(y))
		= \alpha(y \cdot p(x)) = \alpha(y) \cdot q \alpha(x).
	\]
	To prove compatible meet-preserving. Let $x,y$ be compatible elements then
	$\alpha(x \mt y) = \alpha(x \cdot p(y)) = \alpha(x) \cdot q \alpha(y) = \alpha(x) \mt \alpha(y)$.
\end{proof}

Let $\theta\colon S \to T$ be a homomorphism of inverse semigroups.
For each supported action $(X , p)$ of $T$ define the set
 \[
	\theta^{\ast}(X) = \{ (x,e) : p(x) = \theta(e)\}
\]
with action $(x, e) \cdot s = (x \cdot \theta(s), s^{-1}es)$ and support $\theta^{\ast}(p)(x,e) = e$.
Moreover, for each morphism $\alpha\colon (X,p) \to (Y,q)$ in \catnamed{T}{act} define the function
$\theta^{\ast}(\alpha)\colon \theta^{\ast}(X) \to \theta^{\ast}(Y)$ by $\theta^{\ast}(\alpha)(x,e) = (\alpha(x),e)$.

\begin{prop}\label{prop: supported direct-image}
Let $S$ and $T$ be inverse semigroups, and $\theta\colon S \to T$ be a homomorphism.
Then, $\theta^{\ast}\colon \catnamed{T}{act} \to \catnamed{S}{act}$ is a functor. 
\end{prop}
\begin{proof}
	Let $(X,p)$ be in \catnamed{T}{act}, we prove that $ \theta^{\ast}(X,p) = (\theta^{\ast}(X), \theta^{\ast}(p)$
	is in \catnamed{S}{act}.
	Note that the action is well-defined as $p(x \cdot \theta(s)) = \theta(s)^{-1}p(x)\theta(s) = \theta(s^{-1}es)$.
	We check the defining axioms of a supported action.
	(2) holds since $(x,e) \cdot e = (x \cdot \theta(e), e) = (x \cdot p(x), e) = (x,e)$.
	(1) and (3) follow immediately from the definition.

	Now, let $\alpha\colon (X,p) \to (Y,q)$ be a morphism in \catnamed{T}{act}, we prove that $\theta^{\ast}(\alpha)$
	is a morphism in \catnamed{S}{act}.
	One can immediately see that $\theta^{\ast}(q)\theta^{\ast}(\alpha) = \theta^{\ast}(p)$. Condition (SM2) follows by
\[
	\theta^{\ast}(\alpha)((x,e) \cdot s) = \theta^{\ast}(\alpha)((x \cdot \theta(s), s^{-1}es)
= (\alpha(x) \cdot \theta(s), s^{-1}es) = \theta^{\ast}(\alpha)(x,e) \cdot s.\]
\end{proof}

We call
$\theta^{\ast}$ the \emph{direct-image functor} of $\theta$.

\begin{lem} 	Let  $\theta\colon S \to T$  be a homomorphism of inverse semigroups, and $(X,p)$ be a supported action of $T$. 
	\begin{enumerate}
	\item 
	Let $(x,e), (y,f) \in \theta^{\ast}(X)$. Then,
	$(x,e) \leq (y,f)$ if and only if $x \leq y$ and $e \leq f$.
	\item 
		A set of elements $ \{(x_{i},e_{i}): i \in I \}$ in $\theta^{\ast}(X)$ is compatible  if and only if the set $ \{x_{i}: i \in I\}$ is
	compatible in $X$.
\end{enumerate}
\end{lem}
\begin{proof}
	(1) By definition $(x,e) \leq (y,f)$ if and only if
	\[
		(x,e) = (y,f) \cdot \theta^{\ast}(p)(x,e) = (y,f) \cdot e = (y \cdot p(x), fe).
	\]
	Moreover, $y \cdot p(x) = x$ and $fe = e$ if and only if $x \leq y$ and $e \leq f$.
	So together $(x,e) \leq (y,f)$ if and only if $x \leq y$ and $e \leq f$.

	\noindent
	(2)
	Let $(x_{i},e_{i})$ for $i \in I$ be a set of pair-wise compatible elements. Then,
	for all $i,j \in I$
	\[
	 (x_{i} \cdot p(x_{j}), e_{i}e_{j}) 	= (x_{i} \cdot \theta(e_{j}), e_{i}e_{j}) = (x_{i}, e_{i}) \cdot p(x_{j}, e_{j})
	= (x_{j},e_{j}) \cdot p(x_{i},e_{i})
	= (x_{j} \cdot p(x_{i}), e_{i}e_{j})
	.\]
	Hence, all $x_{i}$ are pair-wise compatible. The reverse argument holds by the same equality.
\end{proof}

In \cite{LawKud2014}, it was stated explicitly that for an  inverse semigroup of idempotents $E$, a presheaf of sets over $E$ is the same thing as a supported action of $E$.
It is then natural to ask when is a supported action a sheaf. We follow \cite{lawson2021morita} where the notion of module for a 
pseudogroup was first described. We will call such actions \emph{sheaf actions} and give an equivalent, but more succinct, definition. 
Let $S$ be a pseudogroup.
We call a supported action $(X,p)$ of $S$ a \emph{sheaf action} (or \emph{$S$-sheaf}) if for any set  of
right compatible elements there exists a join.

\begin{prop}[First properties of sheaf actions] \label{prop: properties of sheaf}
	
	Let $S$ be a pseudogroup with sheaf action $(X,p)$. Then,
	\begin{enumerate}
		\item If the join $\bigvee_{i \in  I} s_{i}$ exists in $S$ and $x \in X$ then
			\[
				\left( \bigvee_{i \in  I} s_{i} \right)^{-1} p(x) \left( \bigvee_{i \in  I} s_{i} \right)
				= \bigvee_{i \in  I} s_{i}^{-1}p(x)s_{i}
			.\]
		
		\item If the join $\bigvee_{i \in  I} s_{i}$ exists in $S$ then
	\[
		x \cdot \bigvee_{i \in  I} s_{i} = \bigvee_{i \in  I} (x \cdot s_{i})
	\]
	for all $x \in X$.
	\item 
	If $x_{i}$ is set of compatible elements then
	\[
		p\left(\bigvee_{i \in  I} x_{i}\right) = \bigvee_{i \in  I} p(x_{i})
	.\]
	\item 
	Then, if the join $\bigvee_{i \in  I} x_{i}$ exists in $X$ then
	\[
		\left(	\bigvee_{i \in  I} x_{i} \right) \cdot s = \bigvee_{i \in  I} (x_{i}\cdot s)
	\]
	for all $s \in S$.
	\item 
	The poset $(X, \leq)$ has a minimum element, denoted by $x_0$, and $p(x_0) = 0$.
	Moreover, $x \cdot 0 =x_0$ and $x_0 \cdot s = x_0$, for all $x \in X$ and $s \in S$.
	\end{enumerate}
\end{prop}

\begin{proof}
	\begin{enumerate}
		\item This is a consequence of \Cref{lem: meet p},
			\[
\left( \bigvee_{i \in  I} s_{i} \right)^{-1} p(x) \left( \bigvee_{j \in  I} s_{j} \right) = \bigvee_{i,j \in I} s_{i}^{-1}p(x)s_{j}
= \bigvee_{i,j \in  I} p(x \cdot s_{i} \mt s_{j}) = \bigvee_{i \in  I} p(x \cdot s_{i})
			.\]
		\item 
	Since $s_{j} \leq \bigvee_{i \in  I} s_{i}$ for all $j \in I$
	it follows that $x \cdot s_{j} \leq x \cdot (\bigvee_{i \in  I} s_{i})$ for all $j \in I$. Since 
	all $x \cdot s_{j}$ have a common upper-bound they are pairwise compatible and hence have
	a unique join which we denote by 
	$h \df \bigvee_{i \in  I} (x \cdot s_{i}). $ Let $k \df  x \cdot (\bigvee_{i \in  I} 
	s_{i})$. By construction
	\[
h= 	\bigvee_{i \in  I} (x \cdot s_{i})\leq x \cdot \left(\bigvee_{i \in  I} s_{i}\right) = k 
	.\]
	Since $p$ is order-preserving $p(h) \leq p(k)$. Note that
	$p(h) \geq \bigvee_{i \in  I} p(x \cdot s_{i})$ and hence by part (1)
	\[
		p(h) \geq \bigvee_{i \in  I} p(x\cdot s_{i})  = p\left(x \cdot \bigvee_{i \in  I} s_{i}\right) = p(k).
	\]
	Therefore, $p(h) = p(k)$ and so $h = k \cdot p(h) = k \cdot p(k) = k$.
	
	\item 
	Since $x_{j} \leq \bigvee_{i \in  I} x_{i}$ for all $j \in I$ and $p$ is order-preserving then
	$\bigvee_{i \in  I} p(x_{i}) \leq p(\bigvee_{i \in  I} x_{i})$.
	Note that by (2)
	\[
		\bigvee_{i \in  I} x_{i} \cdot \left(\bigvee_{j \in I} p(x_{j})\right) =
		\bigvee_{j \in  I} \left( \bigvee_{i \in  I} x_{i} \cdot p(x_{j})\right) = \bigvee_{j \in  I} x_{j}.
	\]
	Therefore, $p(\bigvee_{i \in  I} x_{i}) \leq \bigvee_{i \in  I} p(x_{i})$.
	
	\item 
	Since $x_{j} \leq \bigvee_{i \in  I} x_{i}$ then $x_{j} \cdot s \leq 
	(\bigvee_{i \in  I} x_{i}) \cdot s$ for all $j \in I$ and there exists the join of elements
$\bigvee_{i \in  I} (x_{i}\cdot s) \leq (\bigvee_{i \in  I} x_{i}) \cdot s$.
By part (3) and that $S$ is infinitely distributive
\[
	p\left( \left(\bigvee_{i \in  I} x_{i}\right) \cdot s\right) =s^{-1} p\left(\bigvee_{i \in  I} x_{i}\right)s = s^{-1}\left( \bigvee_{i \in  I} p(x_{i})\right) s
	= \bigvee_{i \in  I} s^{-1}p(x_{i})s = \bigvee_{i \in  I} p(x_{i} \cdot s)
	= p\left(\bigvee_{i \in  I} (x_{i} \cdot s)\right).
\]
	This proves $\bigvee_{i \in  I} x_{i} \cdot s = \bigvee_{i \in  I} (x_{i} \cdot s)$.
	\item 
	Note that elements of the empty set are right compatible vacuously so their join exists and is the unique minimum
	element of $X$ which we denote by $x_0$. Since $x_0 \cdot 0 \leq 0$, then $x_0 \cdot 0 = x_0$.
	Therefore, $p(x_0) = p(x_0)0 = 0$. Let $x \in X$. Then, $x \geq x_0$, and hence $x \cdot 0 = x \cdot p(x_0) = x_0$.
	Moreover, since $p(x_0 \cdot s) = s^{-1}p(x_0)s = 0$, $x_0 \cdot s = (x_0 \cdot s) \cdot 0 = x_0$ for all $s \in S$.
	\end{enumerate}
\end{proof}

\begin{lem} \label{lem: morphism joins}
	Let $S$ be a pseudogroup and let $(X,p), (Y,q)$ be $S$-sheaves. Then, a morphism of supported actions
	$ \alpha\colon (X,p) \to (Y,q)$ preserves compatible joins.
\end{lem}

\begin{proof}
	Let $ \{x_{i} : i \in I\} \subseteq X$ be a compatible subset of elements then, by \Cref{lem: morphism properties},
	$ \{ \alpha(x_{i}) : i \in I \} $ is compatible in $Y$.
	The join $\alpha(\bigvee_{i \in  I} x_{i}) \geq \alpha(x_{j})$ for all $j \in I$.
	Hence, $\bigvee_{i \in  I} \alpha(x_{i}) \leq \alpha(\bigvee_{i \in  I} x_{i})$.
	Taking $q$ on both sides we note that 
	 \[
		q\left(\bigvee_{i \in  I} \alpha(x_{i})\right) = \bigvee_{i \in  I} p(x_{i}) = p\left( \bigvee_{i \in  I} x_{i}\right)
		= q \alpha\left( \bigvee_{i \in  I} x_{i}\right)
	.\]
	So the joins are preserved.
\end{proof}

\begin{lem}[{\cite{lawson2021morita}}] \label{lem: dist}
	Let $S$ be a pseudogroup with sheaf action $(X,p)$. Suppose that $\bigvee_{i \in  I} y_{i }$ exists and $x \in X$ is compatible with all $y_{i}$.
	Then, $\bigvee_{i \in  I} x \mt y_{i}$ exists and
	\[
		x \mt \left(\bigvee_{i \in  I} y_{i}\right) = \bigvee_{i \in  I} x \mt y_{i}
	.\]
\end{lem}

\begin{defn} \label{defn: sheaf action}
Let $S$ be a pseudogroup. Define the category $\catnamed{S}{sheaf}$ to be the full subcategory of $\catnamed{S}{act}$ having objects all  sheaf actions of $S$.
\end{defn}

\begin{ex}\label{example: cont functions}
	We give a list of examples.
	\begin{enumerate}[leftmargin=*]
		\item 
		Let $S$ be any pseudogroup. Then, by the Munn representation, $S$ acts on
		$E(S)$ by conjugation $e \cdot s = s^{-1}es$. Hence, $E(S)$ is a supported action
		of $S$ with support the identity on  $E(S)$. Since all idempotents are pairwise compatible
		with each other in a pseudogroup, it follows that any right compatible subset of $E(S)$ 
		has a join. Hence, $(E(S), \id_{E(S)})$ is an $S$-sheaf.
		\item For any inverse semigroup $S$ the right regular representation defines
		a supported action $(S, \mathbf{d})$. However, if $S$ is a pseudogroup this is not necessarily
		an $S$-sheaf. For example, consider $\mathbb{Z}$ as a discrete space, then
		$\mathcal{I}( \mathbb{Z})$ is the set of all partial bijections on $\mathbb{Z}$ and 
		a pseudogroup. 
		Consider the following two elements $\id_{\{1,2\}}, g \in \mathcal{I}(\mathbb{Z})$. Where,
		$g\colon \{2,3 \} \to  \{1, 2\}$ defined by $2 \mapsto 2$ and $3 \mapsto 1$. Then,
		\[
			\id_{ \{1,2\}} \cdot \mathbf{d}(g) = \id_{ \{2\}} = g \cdot \mathbf{d}(\id_{ \{1,2\}}).
		\]
		However, their join cannot exist, since any function $f \in \mathcal{I}( \mathbb{Z})$ would
		have to restrict to $g$ and $\id_{ \{1,2\}}$ and hence send $3$ and $1$ to $1$.
		\item  An important example comes from the sheaf of continuous functions.
		Let $X$ be a topological space. Denote by $\mathcal{C}(X)$,
		the set of $\mathbb{R}$-valued continuous functions on open subsets of $X$,
		that is the set $ \{ f\colon U \to \mathbb{R} : U \in \Omega(X)\}$.
		The pseudogroup of all partial homeomorphisms on $X$, denoted
		$\mathcal{I}(X)$, acts on $\mathcal{C}(X)$ as follows:
		Let $f\colon W \to \mathbb{R}$ be an element of $\mathcal{C }(X)$
		and $\xi\colon  U \to V$ be an element of $\mathcal{I}(X)$.
		Then,
		\[
			f \cdot \xi\colon \xi^{-1}(V \cap W) \to \mathbb{R}
		\]
		is the function
		defined by $x \mapsto f \xi(x)$.
		With this action $\mathcal{C}(X)$ is a supported action of $\mathcal{I}(X)$ 
		with support map $p\colon \mathcal{C}(X) \to E( \mathcal{I}(X))$ defined by
		$p(f) = \id_{\dom f}$, the identity on the domain of $f$.
		It then follows that $\mathcal{C}(X)$ is a sheaf action since
		elements of $\mathcal{C}(X)$ are right compatible if and only if they
		agree where their domains intersect. For any set of right compatible 
		elements $ \{f_{i}\colon W_{i} \to  \mathbb{R}| i \in I\}$ we define their join
		$f\colon \bigcup_{i \in  I} W_{i} \to \mathbb{R}$ by
		$f(x) = f_{i}(x_{i})$ if $x_{i} \in W_{i}$.
		\end{enumerate}
\end{ex}

\begin{prop} \label{prop: direct-image}
	Let $\theta\colon S \to T$ be a morphism of pseudogroups. Then, the direct-image functor maps sheaves to sheaves, that is
	$\theta^{\ast}\colon \catnamed{T}{sheaf} \to \catnamed{S}{sheaf}$. Moreover, if $\theta $ is an isomorphism then
	$\theta^{\ast}$ is an equivalence of categories.
\end{prop}

\begin{proof}
	Let $(X,p)$ be a sheaf action. We show $\theta^{\ast}(X,p)$ is a sheaf action.
	Let $(x_{i},e_{i})$ for $i \in I$ be a set of pairwise compatible elements in $\theta^{\ast}(X,p)$. Then,
	all $x_{i}$ are pairwise compatible so their join exists $\bigvee_{i \in  I} x_{i} \in X$ and
	by \Cref{prop: properties of sheaf} and that $\theta $ preserves joins
	\[
		p\left(\bigvee_{i \in  I} x_{i}\right) =
		\bigvee_{i \in  I} p(x_{i}) = \bigvee_{i \in  I} \theta(e_{i}) = \theta\left(\bigvee_{i \in  I} e_{i}\right).
	\]
	Therefore, by part (2) of \Cref{prop: supported direct-image} it follows that
	\[
		\bigvee_{i \in  I} (x_{i}, e_{i}) = \left(\bigvee_{i \in  I} x_{i}, \bigvee_{i \in  I} e_{i}\right)
	.\]

	If $\theta $ is an isomorphism with inverse $\phi$ then the pair
	$\theta^{\ast}$ and $\phi^{\ast}$ form an equivalence of categories.
\end{proof}

We recall a result by Lawson and Resende \cite{lawson2021morita} that allows us to construct
a universal sheaf action from a supported action with minimum element. A supported action with a minimum element is said to be
\emph{pointed}.
For a supported action $(X,p)$ of an inverse semigroup $S$, a \emph{right ideal} is a subset $A \subseteq X$ which is an order-ideal and such that
all elements of $A$ are pairwise right compatible. Denote the set of all right ideals of $X$ by $\mathcal{R}(X)$.
There is a canonical injective function $j\colon X \to \mathcal{R}(X)$ given by $j(x) = x^{\downarrow}$.

\begin{lem}[{\cite[Lemma 3.8]{lawson2021morita}}] \label{lem: uni comp}
	Let $S$ be a pseudogroup and $(X,p)$ be a pointed supported action of $S$. Then,
	$\mathcal{R}(X) $ can be made into a sheaf action such that
	for any morphism, $\alpha\colon X \to Y$, to a sheaf action $Y$
	there exists a unique morphism $\overline{\alpha }\colon \mathcal{R}(X) \to Y$ such that the following diagram commutes:
	\begin{equation}
	\begin{tikzcd}
		X \ar[r, "j", hook] \ar[d, "\alpha"'] & \mathcal{R}(X) \ar[dl, "\overline{\alpha}", dashed] \\
		Y &
	\end{tikzcd}
	\end{equation}
	
\end{lem}

\begin{ex} 
	\hspace{1em}
	\begin{enumerate}[leftmargin=*]
		\item 
		This example comes from \cite{lawson2021morita}. Let $S$ be a pseudogroup.
		In \Cref{example: cont functions} we saw that it 
		is not necessary that $S$ is a sheaf action of itself.
		However, $S$ has a minimum element so, by \Cref{lem: uni comp}, $\mathcal{R}(S)$
		is an $S$-sheaf with support $p\colon \mathcal{R}(S) \to E(S)$ given by
		$p(A) = \bigvee_{a \in A} \mathbf{d}(a)$ and action
		$A \cdot s = \{as: a \in A\}$.
		\item 
		Let $S$ be an inverse semigroup.
		In \cite{LawKud2014} it was shown that for any presheaf over $E(S)$, $(X,p)$, that is a supported action of $E(S)$,
		the set $S \ast X = \{(s,x) \in S \times X: \mathbf{r}(s) = p(x)\}$ is a supported action of $S$ 
		with support $p(s,x) = \mathbf{d}(s)$ and action
		\[
			(s,x) \cdot t = (st, x \cdot \mathbf{r}(st))
		.\]
		This construction is functorial and is the left adjoint of the forgetful functor from the category 
		of supported actions of $S$ to the category of supported actions of $E(S)$. We call it a
		\emph{free supported action} of $S$.

		Let $S$ be a pseudogroup and $(X,p)$ be in \catnamed{E(S)}{sheaf}. Then, by \Cref{prop: properties of sheaf},
		$X$ has minimum element $x_0$. It follows that the supported action
		$S \ast X $ has minimum element $(x_0, 0)$ and so, by \Cref{lem: uni comp}, $\mathcal{R}(S \ast X)$ 
		is  in \catnamed{S}{sheaf}. Since composition of left adjoints is left adjoint,
		the functor from \catnamed{E(S)}{sheaf} to \catnamed{S}{sheaf} sending  $X \to \mathcal{R}(S \ast X)$ 
		is the left adjoint of the forgetful functor. We call this the free $S$-sheaf over $X$.
	\end{enumerate}
	
\end{ex}

We now justify calling pseudogroup modules sheaf actions by 
proving that the category \catnamed{S}{sheaf} is a Grothendieck topos. This result first appears as
\cite[Theorem 4.8]{lawson2021morita}, however here we give a direct proof.
Let $C^{l}(S)$ be the category defined as having objects the idempotents $E(S)$ and 
morphisms pairs $(e,s) \in E(S) \times S$  with $\mathbf{r}(s) \leq e$, where $(e,s) $ is defined to be a morphism from $\mathbf{d}(s)$ to $e$. We call this the \emph{(right) Leech category} of $S$
after Jonathan Leech who studied such categories in detail \cite{LeechConstruction},
although the original definition is due to Loganathan \cite{Loganathan}.

We recall the following result and give a sketch proof.
\begin{lem}[{\cite{funk2010universal, Loganathan}}] \label{lem: presheaf equiv}
	Let $S$ be an inverse semigroup. The category of right supported actions of $S$ is equivalent to the
	category of presheaves on $C^{l}(S)$.
\end{lem}

\begin{proof}
Let $F\colon C^{l}(S)^{\op} \to \mbox{Set} $ be a presheaf.
Denote the sets $F(e)$ by $X_e$ for all $e \in E(S)$.
Let $X$ be the disjoint union $X = \bigsqcup_{e \in E(S)} X_e$ and $p\colon X \to E(S)$ be the indexing map, that is
$p(x) = e$ if $x \in X_{e}$.
Let $s \in S$ and $x \in X_e$. Then, $(p(x), p(x)s) = (e,es)$ is a morphism in $C^{l}(S)$ since
$\mathbf{r}(es) = ess^{-1} \leq e$. Hence, this defines the function $F(p(x),p(x)s)\colon X_{p(x)} \to X_{s^{-1}p(x)s}$. 
We define a right action on $X$ by
\[ x \cdot s =  F(p(x),p(x)s) (x) \in F_{s^{-1}p(X)s}. \]
Then, $(X,p)$ is a supported action of $S$.

Now, let $(X,p)$ be a supported action of $S$.
We construct a functor $F\colon C^{l}(S)^{\op} \to \mbox{Set}$.
For each $e \in E(S)$, define $F(e) = p^{-1}(e)$. For each $(e,s) \in C^{l}(S)$, define
$F(e,s)\colon X_e \to X_{s^{-1}es}$ to be the map induced by the action $x \mapsto x \cdot s$. 
\end{proof}

We define the basis of a Grothendieck topology $K$ on $C^{l}(S)$ by  
\[
	\{(e,f_{i}) :  i \in I\} \in K(e) \iff f_{i} \in E(S) \mbox{ and } \bigvee_{i \in  I} f_{i} = e
.\]

\begin{prop}
	Let $S$ be a pseudogroup.
	Then, the category \catnamed{S}{sheaf} is equivalent to 
	the category of sheaves on the site $(C^{l}(S), K)$.
\end{prop}

\begin{proof}
We start by proving that $K $ is a well-defined basis of a Grothendieck topology on $C^{l}(S)$ by checking
the axioms as given in \cite[Sec. III.2]{sheaves}. The axioms are immediate except one, since we don't
have all pullbacks in $C^{l}(S)$ we must prove that for every cover $ \{(e,f_{i}) : i \in I\} \in K(e)$
and any morphism $(e,s) \in C^{l}(S)$ there exists a cover $ \{(\mathbf{d}(s), h_{j}) : j \in J\} \in K(\mathbf{d}(s))$
such that for each $j$, $(e,s)(\mathbf{d}(s), h_{j}) = (e,sh_{j})$ factors through some $f_{i}$.

Note that for the cover $ \{(e, f_{i}) : i \in I\} \in K(e)$ we can define
 \[
 	\{ (\mathbf{d}(s), s^{-1} f_{i} s) : i \in I\}
 \]
 to be a cover of $\mathbf{d}(s) $ since, by infinite distributivity, 
 $\bigvee_{i \in  I} s^{-1} f_{i }s = s^{-1} (\bigvee_{i \in  I} f_{i } )s = s^{-1}es = s^{-1}s$.
Moreover,
 \[
	 (e,s)(\mathbf{d}(s), s^{-1} f_{i}s) = (e, f_{i}s) =  (e, f_{i}) (f_{i}, f_{i}s).
 \]
So $K$ is indeed a basis. 

	To show the equivalence categories we note that, by \Cref{lem: presheaf equiv}, it is enough to prove a
	supported action is a sheaf action if and only if the associated presheaf is a sheaf, with respect to $K$.
	Take $(X,p)$ to be a sheaf action. Let $R= \{(e, f_{i}): i \in I\}$ be a cover, that is $R \in K(e)$. Then,
	a matching family on $R$ is a set of elements $ \{x_{i}: i \in I\} $ in $X$ such that $p(x_{i}) = f_{i}$ 
	and 
	 \[
		x_{i} \cdot (f_{i}, f_{i}f_{j}) = x_{j} \cdot (f_{j}, f_{i}f_{j})
	\]
	for all $i,j \in I$. Note that this is equivalent to asking that $x_{i}$ are all pairwise compatible.
	Hence, by definition of being an $S$-sheaf $x \df \bigvee_{i \in  I} x_{i}$ exists. Furthermore,
	by \Cref{prop: properties of sheaf}, $p(x) = \bigvee_{i \in  I} p(x_{i}) = e$, and
	$x \cdot (e, f_{i}) = x \cdot p(x_{i}) =  x_{i}$.
	Hence, $x$ is a unique amalgamation for $ \{x_{i}: i \in I\}$. So $(X,p)$ defines a sheaf on the site.

	Suppose that $F\colon C^{l}(S)^{\op} \to \mbox{Set}$  is a sheaf on the site, and let $(X,p)$ be
	the corresponding supported action from \Cref{lem: presheaf equiv}.
	Let $ \{x_{i}: i \in I\} \subseteq X$ 
	be a subset of pairwise compatible elements. Then,
	\[
		R = \left\{\left( \left(\bigvee_{i \in  I} p(x_{i})\right),p(x_{i})\right) : i \in I\right\}
	\]
	is a cover for $ \bigvee_{i \in  I} p(x_{i})$. By pairwise compatibility,
	$x_{i}$ is a matching family for $R$. Hence, there exists a unique element $x \in X$ such that
	$p(x) = \bigvee_{i \in  I} p(x_{i})$ and
	$x \cdot p(x_{i}) = F( p(x), p(x_{i}))(x) = x_{i}$. This implies that $x$ is the join $\bigvee_{i \in  I} x_{i}$. So 
	$X$ is a sheaf action.
\end{proof}

\section{Groupoid étale spaces} \label{section: groupoid spaces}

In this section, we recall the notion of module for an étale groupoid as was first introduced in \cite{moerdijk1988classifying},
and developed in \cite{Miller2023, steinberg2014modules}.
Let $G$ be an \'{e}tale groupoid and $\mathcal{X}$ a topological space.
A continuous map $\tau\colon \mathcal{X} \to G_{0}$ is called an \emph{anchor map} for $\mathcal{X}$.
Given an anchor map $\tau$, denote the pullback space $\{ (x,g) \in \mathcal{X} \times G : \tau(x) = \mathbf{r}(g)\}$
by $\mathcal{X} \times_{G_0} G$.
A continuous map $a\colon \mathcal{X} \times_{G_0} G \to \mathcal{X}$ is called an \emph{action map}
for $\mathcal{X}$.
We write $ \exists x \cdot g$ when $(x,g) \in \mathcal{X} \times_{G_0} G$ and 
denote the image of the action map $a(x,g)$ by $x \cdot g$.
A (right) \emph{$G$-space} is a topological space $ \mathcal{X}$ with anchor map $\tau $ and action map $a$ such that:
	\begin{enumerate}
		\item $x \cdot \tau(x) = x$ for all $x \in \mathcal{X}$.
		\item  $\tau(x \cdot g) = d(g)$ whenever $ \exists x \cdot g$.
		\item $(x \cdot g) \cdot h = x \cdot gh$ whenever $ \exists x \cdot g$ and $ \exists gh$.
	\end{enumerate}
We denote a $G$-space by the pair $(\mathcal{X}, \tau)$, or just $\mathcal{X}$.

\begin{defn}
	Let $G$ be an étale groupoid. Define the category \catnamed{G}{space} to have as objects all $G$-spaces
	and as morphisms 
$\alpha\colon (\mathcal{\mathcal{X}}, \tau) \to  (\mathcal{Y}, \rho)$ continuous maps $ \alpha\colon X \to Y$
satisfying the following two conditions:
\begin{enumerate}[label=(GM\arabic*)]
	\item  $\alpha(x \cdot g) = \alpha(x) \cdot g$ for all $x \in \mathcal{X}$ and $g \in G $ such that $\tau(x) = \mathbf{r}(g)$.
	\item $\tau = \rho \alpha$.
\end{enumerate}

\end{defn}

A $G$-space is called \emph{étale} if the anchor map is a local homeomorphism. For convenience we will also call an 
étale $G$-space a \emph{$G$-espace}.

\begin{defn}
	Let $G$ be an étale groupoid. The category \catnamed{G}{espace} is defined as the full subcategory of
	\catnamed{G}{space} having as objects all étale $G$-spaces.
	Note by \Cref{lem: homeo triangle}, if $\alpha$ is a morphism in \catnamed{G}{espace} then $\alpha$ is 
	necessarily a local homeomorphism.
\end{defn}

\begin{rem}
	In \cite{CandM} a `$G$-espace' as defined above is called a `$G$-sheaf'. We have changed terminology to
	reserve the word `sheaf' for pseudogroup module, and to be consistent with the notion of étale space as given
	in \cite[Sec. II]{sheaves}. In \cite{Miller2023} the author calls a $G$-space
	 `étale' if it is $G$-espace which is also `basic'.
\end{rem}

\begin{ex}
	Let $G$ be any étale groupoid. We give a list of $G$-espaces.
	\begin{enumerate}[leftmargin=*]
		\item The groupoid $G$ acts on its identity space $G_0$ with action $e \cdot g = \mathbf{d}(g)$ 
		for $\mathbf{r}(g) = e$. The anchor map is simply the identity on $G_0$.
		\item The groupoid $G$ acts on itself with action $h \cdot g = hg$ for all 
		$\mathbf{d}(h) = \mathbf{r}(g)$. The anchor map is $ \mathbf{d}\colon G \to G_0$ which
		is a local homeomorphism by assumption.
	\item In \cite{crainic1999homologytheoryetalegroupoids} it is stated that from
	any étale space over $G_0$ we can construct the free $G$-espace. Let
	$ \rho\colon \mathcal{X} \to G_0$ be local homeomorphism. Then, the pullback 
	 \[
		\mathcal{X} \times_{G_0} G = \{ (x,g) : \rho(x) = \mathbf{r}(g)\}
	\]
	is a $G$-espace with anchor map defined by $(x, g) \mapsto \mathbf{d}(g)$
	and action $(x,g) \cdot h = (x,gh)$. This construction
	defines a functor from the category \catnamed{G_0}{espace} to
	the category \catnamed{G}{espace} which is left adjoint to the forgetful functor,
	hence why it is called the free $G$-espace.
	\item Another example from \cite{crainic1999homologytheoryetalegroupoids} is the constant espace.
	Let $X$ be any set.
	Then, $X \times G_0$ is a topological space with the product topology and assuming $X$ to be discrete. 
	The projection $\rho\colon X \times  G_0 \to G_0$ taking $(x,e) \mapsto e$ is then a local homeomorphism
	and $(X \times G_0, \rho)$ is a $G$-espace with the trivial action
	$(x,e) \cdot g = (x, \mathbf{d}(g))$.
\end{enumerate}
\end{ex}

Let $\phi\colon G \to H$ be a continuous functor. For each $(\mathcal{X}, \rho)$ in \catnamed{H}{espace}
we define the space $\phi^{\ast} \mathcal{X}$ to be the pullback
 $ \{(x,e) \in \mathcal{X} \times G_0: \rho(x) = \phi(e)\}$. Define the anchor map
$\phi^{\ast}(\rho)\colon \phi^{\ast}(\mathcal{X}) \to G_0$  to be
 the projection $(x,e) \mapsto e$, and the action map to be $(x,e) \cdot g = (x \cdot \phi(g), \mathbf{d}(g))$.
 For each morphism $\alpha\colon (\mathcal{X}, \tau) \to (\mathcal{Y}, \rho)$ 
 in \catnamed{H}{espace} we define the function
$\phi^{\ast}(\alpha)\colon \phi^{\ast} \mathcal{X} \to \phi^{\ast} \mathcal{Y}$ by $(x,e) \mapsto (\alpha(x),e)$.

\begin{prop} \label{prop: groupoid induced}
	Let $\phi\colon G \to  H$ be a continuous functor. Then, $\phi^{\ast}\colon \catnamed{H}{espace} \to 
	\catnamed{G}{espace}$ is a functor. Moreover, if $\phi$  is an isomorphism then
	$\phi^{\ast}$ defines an equivalence of categories.
\end{prop}

\begin{proof}
	Let $( \mathcal{X}, \rho)$ be in \catnamed{H}{espace}. We prove that $ \phi^{\ast}( \mathcal{X}, \rho)
	= (\phi^{\ast}(\mathcal{X}), \phi^{\ast}(\rho))$ is in \catnamed{G}{espace}.
	By \Cref{lem: pullback} the pullback of a local homeomorphism is a local homeomorphism. Hence, it is enough to check
	the conditions of being a $G$-space. Note that $(x,e) \cdot e = (x \cdot \phi(e), e) = (x,e)$ as
	$\phi(e) = \rho(x)$.
	We show that the action map is continuous. Since $\phi^{\ast}(\mathcal{X})$
	has the subspace topology of the product $\mathcal{X} \times G_0$ it is enough to show that the maps
	$\phi^{\ast}\mathcal{X} \times G \to  \mathcal{X}$ defined by $((x,e),g) \mapsto x \cdot \phi(g)$
	and $\phi^{\ast}\mathcal{X} \times G \to  G_0$ defined by $((x,e), g) \mapsto \mathbf{d}(g)$ are continuous.
	The first map is the projection $(x,e) \mapsto x$ followed by the action map of $H$, so it is continuous.
	The second map is the projection projection followed by $\mathbf{d}\colon G \to G_0$, so is continuous.
	The other two conditions can be seen immediately from the definition.

	Let $\alpha\colon (\mathcal{X}, \tau) \to (\mathcal{Y}, \rho)$ be a morphism in \catnamed{H}{espace}.
	We prove that $\phi^{\ast}(\alpha)$ is a morphism in \catnamed{G}{espace}.
	Let $(x,e) \in \phi^{\ast} \mathcal{X}$. Then,  $\rho \alpha(x) =  \tau(x) = \phi(e)$ and hence
	$(\alpha(x), e) \in \phi^{\ast}(\mathcal{Y})$. Furthermore,
	\[
		\phi^{\ast}(x,e) \cdot g =
		(\alpha(x), e) \cdot g = (\alpha(x \cdot \phi(g)), \mathbf{d}(g)) = \phi^{\ast}(\alpha)( (x,e) \cdot g)
	\]
	whenever $\exists (x,e) \cdot g$. Therefore, $\phi^{\ast}(\alpha) $ is a morphism of \catnamed{G}{espace}.

	Functoriality follows and if $\phi $ has an inverse $\psi: H \to G$, then the pair $\phi^{\ast}$ and
	$\psi^{\ast}$ form an equivalence of categories.
\end{proof}

We call $\phi^{\ast}$ the \emph{pullback functor} of $\phi$.

\section{The functor from \catnamed{S}{sheaf} to \catnamed{G(S)}{espace}} \label{section: F functor}

In \cite{LawsonLenzPseudo} a functor is constructed from pseudogroups ($\catname{PG}^{\op}$) to étale groupoids ($
\catname{Etale}$) by taking completely
prime filters. In this section we will also use filters
to construct a functor from $\catnamed{S}{sheaf} $ to $\catnamed{G(S)}{espace}$, for a fixed pseudogroup  $S$.
This can also be thought of as a non-commutative analogue of the result that étale spaces over Boolean spaces are dual 
to sheaves over Boolean algebras, as seen in \cite{Boolsets}.

For the rest of this section assume $S$ to be a pseudogroup and $(X,p)$ a sheaf action of $S$.
Denote all completely prime filters of the idempotents $E(S)$ by $\mathcal{F}(E(S))$, we equip this space with
topology generated by the basis $\ats_{e}$ for all $e \in E(S)$.
Note the abuse of notation where we also used $\ats_{s}$ for the basis of $G(S)$, the following lemma tells us
this does not matter since if $e \in E(S)$ the two sets can be identified by the homeomorphism $\gamma\colon G_0(S) \to  \mathcal{F}(E(S))$.
We slightly adapt a result of \cite{armstrong2022filtering} to our setting of completely prime filters.

\begin{lem} \label{lem: idempotents identified}
	There is a homeomorphism $\gamma\colon G_0(S) \to \mathcal{F}(E(S))$ given by 
	$F \mapsto F \cap E(S)$, with the inverse given by $F \mapsto F^{\uparrow} = \{s \in S: s \geq e, e \in G\}$.
\end{lem}

\begin{proof}
	In \cite{armstrong2022filtering} they prove that the map $\gamma $ is a bijection for filters, so it 
	is enough to show that $\gamma $, and its inverse, map completely prime filters to completely prime filters.
	If $F \in G_0(S)$ and $\bigvee_{i \in  I} e_{i} \in F \cap E(S)$ then, since $F$ is completely prime, one
	of the $e_{k} \in F$ and by assumption $e_{k} \in F \cap E(S)$.
	Now suppose that $F \in \mathcal{F}(E(S))$
	and $\bigvee_{i \in  I} s_{i} \in F^{\uparrow}$. Then, $\bigvee_{i \in  I} s_{i} \geq e$ for some
	$e \in F$. Since $S$ is a pseudogroup,
	\[
		e =   e \bigvee_{i \in  I} s_{i}  = \bigvee_{i \in  I} es_{i} \in F.
	\]
	Hence, $es_{i} \in E(S)$ for all $i \in I$, and	$es_{k} \in F$ for some $k \in I$. Therefore,
	$s_{k} \in F^{\uparrow}$ by $s_{k} \geq es_{k}$.

	To show it is a homeomorphism we must show it continuous and open. To check these we can
	restrict to the basis of $G_0(S)$ and $\mathcal{F}(E(S))$.
	Note that
	$\gamma^{-1}(\ats_{e}) = \ats_{e}$ since we just complete upwards. Let
	$F \in \ats_{s}$ be an idempotent filter, so it contains some $e \in E(S)$. By being downward-directed
	there exists $f \in F$ an idempotent such that $f \leq s$. Let $g = \bigvee \{e \in E(S) : e \leq s\}$.
	Then, it follows that $\gamma(\ats_{s}) = \ats_{g}$.
\end{proof}

By \Cref{lem: idempotents identified}, we will identify $G_0(S)$ with $\mathcal{F}(E(S))$.
Denote the set of completely prime filters of $X$ by $\mathcal{F}(X)$. Equip
$\mathcal{F}(X)$ with a topology by defining the basis of open sets
$U_{x} = \{ F \in \mathcal{F}(X) : x \in F\}$ for all $x \in X$. This basis is well-defined: the sets cover all of
$\mathcal{F}(X)$ and moreover
if $F \in U_{x} \cap U_{y}$ then, since $F$ is downward-directed,
there exists $z \in F$ such that $F \in U_{z} \subset 
U_{x} \cap U_{y}$.

The following is an immediate consequence of the filters being completely prime.

\begin{lem}\label{lem: preserve joins}
	Let $x = \bigvee_{i \in  I} x_{i}$. Then, $U_{x} = U_{ \bigvee_{i \in  I} x_{i}}$.
\end{lem}

\begin{lem}
	For any completely prime filter $F$ of $X$ the set
	$(p(F))^{\uparrow}$ is a completely prime filter of $E(S)$.
\end{lem}

\begin{proof}
 	 Note that $(p(F))^{\uparrow}$ is a filter since $p$ is order preserving, and as
	 $x_0$ is the unique element such that $p(x_0) = 0$ then $0 \not\in p(F)$.
	 Hence, it is enough show that $(p(F))^{\uparrow}$ is completely prime.
	 Suppose that $\bigvee_{i} e_{i} \in (p(F))^{\uparrow}$.
	 Then, $\bigvee_{i} e_{i} \geq p(x)$ for some
	 $x \in F$. Therefore, by \Cref{prop: properties of sheaf},
	 \[
x = x \cdot p(x) = x \cdot  	\bigvee_{i} e_{i}  = \bigvee_{i} x \cdot e_{i}
	 .\]
	 Since $F$ is completely prime without loss of generality we may take $x \cdot e_{1} \in F$ and therefore
	 $p(x)e_{1} \in p(F)$. By upward closure, $e_{1} \in (p(F))^{\uparrow}$.
\end{proof}
By the previous lemma, we define the function $\mathcal{F}(p)\colon \mathcal{F}(X) \to \mathcal{F}(E(S))$ by $\mathcal{F}(p)(F) = (p(F))^{\uparrow}$.
The following is a useful lemma that we use repeatedly throughout this section.

\begin{lem} \label{lem: identity F}
	Let $F \in \mathcal{F}(X)$. Then, 
	$x \in F$ and $e \in \mathcal{F}(p)(F)$ implies that $x \cdot e \in F$.
\end{lem}

\begin{proof}
	By assumption $e \geq p(y)$ with $y \in F$. By downward-directed there exists $z \in F$ such that $z \leq x,y$.
	Since,
	$z = y \cdot p(z)$ and 
	$p(z) \leq p(y) \leq e$ then
	\[
		x \cdot e \geq x \cdot p(z) = z \in F.
	\]
	By upward closure, $x \cdot e \in F$.
\end{proof}

To prove that $\mathcal{F}(p)$ is a local homeomorphism we use the method of Ganna Kudryavtseva found in
\cite[Lemma 3.4]{Boolsets}; defining an equivalence relation on the preimage under $p$ of a filter.

\begin{lem} \label{lem: comorph disjoint union}
	Let $F$ be a completely prime filter of $E(S)$. Then,
	the preimage $p^{-1}(F) \subseteq X$  is either empty or the disjoint union of completely prime filters in $X$.
\end{lem}

\begin{proof}
	We suppose that the preimage is non-empty.
	We show that there is an equivalence relation on $p^{-1}(F)$ by $x \sim_F y$ if and only if  there exists $a \in 
	p^{-1}(F)$ such that $a \leq x,y$. To prove transitivity note that if $x \sim_F y$ and $y \sim_F z$, then they each
	have lower bounds $a,b$ respectively. Since $a,b \leq y$, they are compatible so
	$p(a \mt b) = p(a)p(b)$ and since $p(a),p(b) \in F$ then $a \mt b$ must be in $p^{-1}(F)$.
	
	We prove that every equivalence class $[x]_F \subset p^{-1}(F)$ is a completely prime filter. 
	Since $p^{-1}(F)$ is upward-closed if  $z \geq y$ and $y \in [x]_{F}$ it implies that $z \in p^{-1}(F)$ and 
	$z \in [x]_{F}$.
	The equivalence class is downward-directed by the definition.
	Now suppose that $\bigvee_{i \in  I} x_{i} \in [x]_F$ then since $p$ is join preserving
	we have $\bigvee_{i \in  I} p(x_{i}) \in F$. Therefore, since $F$ is completely prime we may assume,
	without loss of generality, that $p(x_1) \in F$ 
	and $x_1 \in p^{-1}(F)$. Since $\bigvee_{i \in  I} x_{i} \in [x]_F$ there is $y \leq \bigvee_{i \in  I} x_{i} $ and $x$
	such that $y \in p^{-1}(F)$.
	Since, $y$ and $x_{1}$ have common upper bound in $X$ they are compatible.
	Hence, $p(y \mt x_1) = p(y)p(x_1) \in F$.
 So as $y \mt x_1 \leq y \leq x$, and
	$y \mt x_1 \leq x_1$ then $x_1 \in [x]_F$.
\end{proof}

\begin{lem}\label{lem: local}
		The function $\mathcal{F}(p)\colon \mathcal{F}(X) \to \mathcal{F}(E(S))$ 
		is a local homeomorphism such that $\mathcal{F}(p)|_{U_{x}}$ is injective with image $\ats_{p(x)}$.
\end{lem}

\begin{proof}
	To show continuity it is enough to show the inverse image of a basic open set is open. We prove that
	 \[
		 \mathcal{F}(p)^{-1}(\ats_{e}) = \bigcup_{p(x) \leq e} U_{x}
	 .\]
	One inclusion is immediate from the definition so we will only show the other.
	Let $F \in \mathcal{F}(p)^{-1}(\ats_{e})$. Then,
	$e \in \mathcal{F}(p)(F)$ so there exists $x \in F$ such that $p(x) \leq e$.

	Let $F$ be a filter in $\mathcal{F}(X)$. If $F$ contains $x$ then consider the restriction
	$\mathcal{F}(p)|_{U_{x}}\colon U_{x} \to \ats_{p(x)}$. If $A$ is  an element of $\mathcal{F}(E(S))$ containing $p(x)$ then
	by \Cref{lem: comorph disjoint union} the the equivalence class $[x]_{A}$ is an element of $U_{x}$
	contained in $p^{-1}(A)$. 
	To show that $\mathcal{F}(p)|_{U_{x}}$ is surjective is then enough to show that
	$\mathcal{F}(p)([x]_{A}) = A$.
	By definition of the equivalence relation $\mathcal{F}(p)([x]_{A}) \subseteq A$.
	For the reverse inclusion:
	suppose $e \in A$. Then, both $e$ and $p(x)$ are in $A$ hence $ep(x) = p(x \cdot e) \in A$. So
	$x \cdot e \in p^{-1}(A)$ and furthermore $x$ and $x \cdot e$ have a common lower bound so $x \cdot e \in [x]_{A}$.
	Since $e \geq p(x \cdot e)$ it follows that $e \in \mathcal{F}(p)([x]_{A})$.

	To show that $\mathcal{F}(p)|_{U_{x}}$ is injective: let $F, F' \in U_{x}$ such that
	$\mathcal{F}(p)(F) = \mathcal{F}(p)(F')$. Suppose $y \in F$. Then, since
	$F$ is downward-directed, there exists $z \in F$ such that $z \leq x,y$. By definition,
	$x \cdot p(z) = z$ and since $x \in F'$ and $p(z) \in \mathcal{F}(p)(F) = \mathcal{F}(p)(F')$ then, by
	\Cref{lem: identity F}, $z \in F'$. By upward closure $y \in F'$, so we have proved $F \subseteq F'$. Since this argument
	is symmetric for $F$ and $F'$ we have that $F = F'$ and hence $\mathcal{F}(p)|_{U_{x}}$ is injective.
	Note we've also shown that $\mathcal{F}(p)(U_{x}) = \ats_{p(x)}$ and therefore $\mathcal{F}(p)$ is open.
	Since $\mathcal{F}(p)$ is open, continuous and locally injective it is a local homeomorphism.
\end{proof}

\begin{lem} \label{lem: equal sets}
	Let $F \in \mathcal{F}(X)$ and $A \in G(S)$ such that $\mathcal{F}(p)(F) = \mathbf{r}(A)$. Fix $s \in A$. Then,
 \[
	 \{y \cdot t : y \in F, t \in A\}^{\uparrow} = 
	\{y \cdot s : y \in F\}^{\uparrow}
.\] We denote the set by $F \circ A$.
\end{lem}

\begin{proof}
	Fix $s \in A$. One inclusion is immediate. 
	Let $x \geq y \cdot t$ for some $y \in F$ and $t \in A$.
	By downward-directed there exists an idempotent $e \in \mathbf{r}(A) = \mathcal{F}(p)(F)$ such that
	$es=et \in A$. By \Cref{lem: identity F},
	$y \cdot e \in F$ and
	$x \geq y \cdot t \geq y \cdot et = (y \cdot e) \cdot s $.
\end{proof}

\begin{lem} \label{lem: action is filter}
	Let $F \in \mathcal{F}(X)$ and $A \in G(S)$ such that $\mathcal{F}(p)(F) = \mathbf{r}(A)$. Then,
	\begin{enumerate}
		\item $F \circ A$ is a completely prime filter of $X$,
		\item $(F \circ A) \circ B = F \circ AB$ for all $B$ such that $\mathbf{r}(B) = \mathbf{d}(A)$,
		\item 	$\mathcal{F}(p)(F \circ A) = \mathbf{d}(A)$ and,
		\item  $F \circ \mathcal{F}(p)(F) = F$.
	\end{enumerate}
\end{lem}

\begin{proof}
	Fix $s \in A$.
	We prove that $F \circ A$ is a completely prime filter.
	Suppose that $x \cdot s = x_0$, the minimum element of $X$, for some $x \in F$. Then,
	$x \cdot ss^{-1} = x_0 \cdot s^{-1} = x_0$
	and since $ss^{-1} \in \mathcal{F}(p)(F)$ this implies $x \cdot ss^{-1} = x_0 \in F$, which is a contradiction to $F$ being 
	proper.
	Hence, $F \circ A$ is proper.
	Moreover, by \Cref{steinlem} it is a filter. It is only left to prove $F \circ A$ is completely prime.
	Let $\bigvee_{i \in  I} x_{i} \in F \circ A$. So $\bigvee_{i \in  I} x_{i} \geq y \cdot s$ for some $y \in F$.
	Therefore,
	\[
		y \cdot ss^{-1} \leq \bigvee_{i \in  I} (x_{i}\cdot s^{-1})
	.\]
	Since $y \cdot ss^{-1} \in F$ then $x_{k} \cdot s^{-1} \in F$ for some $k \in I$. Therefore,
	$x_{k} \geq x_{k} \cdot s^{-1}s \in F \circ A$ and so $x_{k} \in F \cdot A$.

	To show that $(F \circ A) \circ B = F \circ AB$ for $\mathbf{d}(A) = \mathbf{r}(B)$ in $G(S)$, we note that
	 action of $S$ on $X$ is associative and so, by \Cref{lem: equal sets}, for
	$s \in A$ and $t \in B$
	\[
		(F \circ  A) \circ B = \{(y \cdot s) \cdot t : y \in F\}^{\uparrow}
		= \{ y \cdot st : y \in F\}^{\uparrow} = F \circ AB 
	.\]
	We now show that
	$\mathcal{F}(p)(F \circ A) = \mathbf{d}(A)$.
	Suppose that $e \in \mathcal{F}(p)(F \circ A)$   
	then $e \geq p(x \cdot s)$ for some $s \in A$ and $x \in F$. Therefore,
	\[
		e \geq s^{-1}p(x)s \in A^{-1} \cdot \mathbf{r}(A) \cdot A = \mathbf{d}(A)
	.\]

	For the other inclusion, take $e \in \mathbf{d}(A)$. Then, there exists some $a \in A$ such that 
	$a^{-1}a \leq e$. By assumption $aa^{-1} \in \mathbf{r}(A) = \mathcal{F}(p)(F)$. Hence,
	$aa^{-1} \geq p(y)$ for some $y \in F$ and,
	\[
		e \geq a^{-1}a \geq a^{-1}p(y)a =  p(y \cdot a) \in  \mathcal{F}(p)(F \circ A)
	.\]
	The last condition, $F \circ \mathcal{F}(p)(F) = F$, follows immediately from
	\Cref{lem: identity F}.
\end{proof}

\begin{lem}
	Let $\alpha\colon (X,p) \to (Y,q)$ be a morphism in \catnamed{S}{sheaf}. Then, 
	$(\alpha(F))^{\uparrow}$ is in $\mathcal{F}(Y)$ for all $F \in  \mathcal{F}(X)$.
\end{lem}

\begin{proof}
	Observe that $(\alpha(F))^{\uparrow}$ is non-empty, downward-directed, and upward-closed. We prove it is also completely prime.
	Suppose
	that $\bigvee_{i \in  I} y_{i} \in (\alpha(F))^{\uparrow}$. Then, $\bigvee_{i \in  I} y_{i} \geq \alpha(x)$,
	for some $x \in F$. Hence,
	 \[
	 	x = x \cdot p(x) \leq x \cdot q(\bigvee_{i \in  I} y_{i}) = x \cdot \bigvee_{i \in  I} q(y_{i})
		= \bigvee_{i \in  I} x \cdot q(y_{i})
	 .\]
	 Since $F$ is completely prime $x \cdot q(y_{j}) \in F$ for some $j \in I$.
	 Since $y_{j} $ and $\alpha(x)$ have a common upper bound, they are compatible.
	 So
	 \[
		 y_{j} \cdot p(x) = \alpha(x) \cdot q(y_{j}) = \alpha(x \cdot q(y_{j})) \in \alpha(F).
	 \]
	 By upward closure  $y_{j} \in (\alpha(F))^{\uparrow}$.
\end{proof}

By the previous lemma, for each $\alpha\colon (X,p) \to  (Y,q) $ in \catnamed{S}{sheaf}, define the map $ \mathcal{F}(\alpha)\colon \mathcal{F}(X) \to  \mathcal{F}(Y)$ by
$\mathcal{F}(\alpha)(F) = (\alpha(F))^{\uparrow}$.

\begin{thm} \label{thm: filters of S}
	Let $S$ be a pseudogroup. Then,
	 $\mathcal{F}\colon \catnamed{S}{sheaf} \to \catnamed{G(S)}{espace}$ is a functor taking
	objects
	 $(X,p)$ to $ \mathcal{F}(X,p) = (\mathcal{F}(X), \mathcal{F}(p))$, and morphisms
	 $\alpha\colon (X,p) \to (Y,q)$ to $\mathcal{F}(\alpha)\colon \mathcal{F}(X) \to  \mathcal{F}(Y)$.
\end{thm}

\begin{proof}
	We start by proving that $ (\mathcal{F}(X), \mathcal{F}(p) )$ is in \catnamed{G(S)}{espace}.
	By \Cref{lem: local} the anchor map
	$\mathcal{F}(p)$ is a local homeomorphism. Let the action map $ \mbox{act}\colon \mathcal{F}(X) \times_{G_0(S)} G(S)$
	be defined by
	\[
		\mbox{act}(F,A) = F \circ A 
		= \{x \cdot t: x \in F, t \in A\}^{\uparrow}.
	\]
	By \Cref{lem: action is filter} the action map
	 is a function
	satisfying all the conditions of being an action map except continuity. 
	We show the action is continuous by proving that 
	\[
		\mbox{act}^{-1}(U_{x}) = \bigcup_{\mathbf{d}(s) \leq p(x)} (U_{x\cdot s^{-1}} \times \ats_{s}) \cap \dom \mbox{act}
	\] for all $x \in X$. Fix $x \in X$ and suppose that $(F,A)$ be in the right side of the equality. By
	assumption there exists  $s \in S$ such that $\mathbf{d}(s) \leq p(x)$,
	$F \in U_{x \cdot s^{-1}}$, $A \in \ats_{s}$, and $\mathcal{F}(p)(F) = \mathbf{r}(A)$. Since,
	$s \in A$ and $x \cdot s^{-1} \in F$ then $x \cdot s^{-1} s \in F \circ A$. By upward closure $x \in F \circ A$
	and so $(F,A) \in \mbox{act}^{-1}(U_{x})$,

	Now to show the other inclusion. 
	Suppose that $F' \in U_{x}$ such that $\mbox{act}(F,A) = F'$.
	 By assumption
	$\mathcal{F}(p)(F) = \mathbf{r}(A)$. Therefore,
	 $p(x) \in \mathbf{d}(A)$  and $p(x) \geq s^{-1}s$ for some $s \in A$.
	 By \Cref{lem: equal sets}, since $x \in F \circ A$ then
	$x \geq y \cdot s$ for  some $y$ in $F$.
	 Since $y \in F$
	 and $ss^{-1} \in \mathbf{r}(A) =  \mathcal{F}(p)(F)$ then, by \Cref{lem: identity F}, 
	$y \cdot ss^{-1} \in F$ and so $x \cdot s^{-1} \geq y \cdot ss^{-1}$ implies $x \cdot s^{-1} \in F$
	by upward closure.

	We now show that the function $\mathcal{F}(\alpha)$ is a morphism in $\catnamed{G(S)}{espace}$. 
	To see that the function is continuous one can check that the following equality holds for all
	$y \in Y$,
	 \[
	 	\mathcal{F}(\alpha)^{-1}(U_{y}) = \bigcup_{\alpha(x) \leq y} U_{x}
	 .\]
	 Condition (GM2), that $\mathcal{F}(q) \circ \mathcal{F}(\alpha) = \mathcal{F}(p)$, holds since $p, q $ and $\alpha$ 
	 are order-preserving. It is left to prove (GM1).
	 Let $F \in \mathcal{F}(X)$ and $A \in G(S)$ such that $\mathcal{F}(p)(F) = \mathbf{r}(A)$, then
	 we claim that $\mathcal{F}(\alpha)(F \circ A) = \mathcal{F}(\alpha)(F) \circ A$.
	 Note that if $y \in \mathcal{F}(\alpha)(F \circ A)$ it implies $y \geq \alpha(x \cdot s) = \alpha(x) \cdot s$ 
	 such that $x \in F$ and $s \in A$. Hence, $y \in  \mathcal{F}(\alpha)(F) \circ A$. The other inclusion
	 is done similarly.
	 We've shown that $\mathcal{F}(\alpha)$ is a morphism and, since
	 $S$-sheaf morphisms are order-preserving, one can see that $\mathcal{F}$ is a functor.
\end{proof}

\begin{rem} \label{rem: alpha local}
	By \Cref{lem: homeo triangle} $\mathcal{F}(\alpha)$ is a local homeomorphism and hence open. In particular,
	$\mathcal{F}(\alpha)(U_{x}) =  U_{\alpha(x)}$.
\end{rem}

\section{The functor from \catnamed{G}{espace} to \catnamed{B(G)}{sheaf}} \label{section: B functor}

Starting with a $G$-espace $(\mathcal{X}, \rho)$
we want to construct a sheaf action of $B(G)$.
Recall that an (open) local section of $\rho$ is
 an open set of $\mathcal{X}$ on which $\rho$ is injective. 
The set of all open local sections of $\rho$ is denoted $\mathcal{B}(\mathcal{X})$.
Recall that $E(B(G))$ is the collection of open sets of $X$. Hence, since $\rho$ is open, it defines a function $\mathcal{B}(\rho)\colon \mathcal{B}(\mathcal{X}) \to E(B(G))$ by
$\mathcal{B}(\rho)(U) = \rho(U)$.

\begin{lem}[{\cite[Lemma 2.9]{antunes2021bicategory}}] \label{lem: action is local}
	The action map of a right $G$-space is a surjective local homeomorphism.
\end{lem}

\begin{lem}
Let $( \mathcal{X}, \rho) $ be a $G$-espace.
Let $A \in \mathcal{B}(\mathcal{X})$ and $U \in B(G)$. Then, the set
$A \star U = \{ a \cdot u | \rho(a) = \mathbf{r}(u) \}$
is an open local section of $\rho $.
\end{lem}

\begin{proof}
	By \Cref{lem: action is local}, $A \star U$ is an open set of  $\mathcal{X}$.
	Suppose $a \cdot u, b \cdot v \in A \star U $ such that $\rho(a \cdot u) = \rho(b \cdot v)$. Then,
	$\mathbf{d}(u) = \rho(a \cdot u) = \rho(b \cdot v) = \mathbf{d}(v)$. Since
	$U $ is a local bisection then $u = v$. By assumption $\rho(a) = \mathbf{r}(u) = \mathbf{r}(v) = \rho(b)$ 
	and hence, by $A$ being a local section, $a = b$.
\end{proof}

Let $\alpha\colon (\mathcal{X}, \rho) \to  (\mathcal{Y}, \tau)$ be a map of $G$-espaces. 
If $U$ is a local section of $ \mathcal{X}$ then, by (GM2) and that $\alpha $ is open, its image $\alpha(U)$ is a local section of $\mathcal{Y}$.
Hence, we define the function $\mathcal{B}(\alpha)\colon \mathcal{B}(\mathcal{X}) \to \mathcal{B}(Y)$ by $U \mapsto \alpha(U)$.

\begin{thm}
	Let $G$ be an étale groupoid.
	There exists a functor $\mathcal{B}\colon \catnamed{G}{espace} \to \catnamed{B(G)}{sheaf}$ taking objects
	$(\mathcal{X}, \rho)$ to $ \mathcal{B}(\mathcal{X}, \rho) = (\mathcal{B}(\mathcal{X}), \mathcal{B}(\rho))$,  with action
	$(A,U) \mapsto A \star U $, and
	morphisms $\alpha\colon (\mathcal{X},\rho) \to (\mathcal{Y}, \tau) $ to $\mathcal{B}(\alpha)\colon \mathcal{B}(\mathcal{X}, \rho) \to \mathcal{B}(\mathcal{Y}, \tau)$.
\end{thm}

\begin{proof}
	Start by showing this is a supported action.
	The action map is a well-defined function and for
	$A \in \mathcal{B}(\mathcal{\mathcal{X}})$ and $U,V \in B(G)$ the equality
	$(A \star U) \star V = A \star UV$ is immediate from the definition.
	Furthermore, $A \star \rho(A) = \{ a \cdot \rho(b) : \rho(a) = \rho(b) \} = A $.
	
	We show that
	$\rho (A \star U) = U^{-1} \rho(A) U$. Let $(a,u) \in A \times U$ such that $\mathbf{r}(u) = \rho(a)$. Then,
	\[
		\rho(a \cdot u) = \mathbf{d}(u) = u^{-1} \mathbf{r}(u) u \in U^{-1}\rho(A)U.
	\] Now suppose that $u^{-1} \rho(a) v \in U^{-1} \rho(A) U$. Then,
	$\mathbf{r}(u) = \rho(a) = \mathbf{r}(v)$ and, since $U$ is a local bisection, this implies that
	$u = v$. 
	Hence, $u^{-1} \rho(a) v = u^{-1} \mathbf{r}(u) u = \mathbf{d}(u) = \rho(a \cdot u)$. 
	
	 We have shown that
	$(\mathcal{B}(\mathcal{\mathcal{X}}), \mathcal{B}(\rho))$ is a supported action of $B(G)$. Let us now show it is a sheaf.
	Suppose that we have a compatible subset $ \{A_{i}: i \in I\}$ in $\mathcal{B}(\mathcal{\mathcal{X}})$.
	Then, we must show that the union $\bigcup_{i \in  I} A_{i}$
	is a right
	section. Suppose that $\rho(a) = \rho(b)$ for $a \in A_{1}$ and $b \in A_2$ without loss of generality. Then,
	since $A_1,A_2$ are compatible we note that \[
		a = a \cdot \rho(a) = a \cdot \rho(b) \in A_1 \cdot \mathcal{B}(\rho)(A_2) = A_2 \cdot \mathcal{B}(\rho)(A_1) \subset A_2
	.\]
	So $a,b \in A_2$ and since $A_2$ is a local section this implies that $a = b$. Therefore,
	$\bigcup_{i \in  I} A_{i}$ is a right 
	section. 

	We now show that $\mathcal{B}(\alpha)$ is a morphism in $\catnamed{B(G)}{sheaf}$. (SM1) holds 
	as we are taking the full image so  $\mathcal{B}(\tau)\mathcal{B}(\alpha) = \mathcal{B}(\tau \alpha) = \mathcal{B}(\rho)$.
	Let $A \in \mathcal{B}(\mathcal{X})$ and $U \in B(G)$ then
	\[
		\alpha(A \star U) = \{ \alpha(a \cdot u): \rho(a) = \mathbf{r}(u)\}
		= \{ \alpha(a) \cdot u: \tau \alpha(a) = \mathbf{r}(u)\} = \alpha(A) \star U
	.\]
	Therefore, $\mathcal{B}(\alpha) $ is a morphism. It follows that $\mathcal{B}$ is a functor.
\end{proof}

\section{The functor $\mathcal{F}$ is a left adjoint} \label{section: F left adjoint}

Let $S$ be a pseudogroup. We prove that the functor $\mathcal{F}\colon S\catname{-sheaf} \to G(S)\catname{-espace}$ is a left adjoint.
The corresponding right adjoint is related to the functor  
$\mathcal{\mathcal{B}}\colon G(S)\catname{-espace} \to BG(S)\catname{-sheaf}$. However,
to return to the category  \catnamed{S}{sheaf} we must compose with another functor.
From the adjunction of \Cref{thm: LawLenz}, the counit map is a 
pseudogroup $\mt$-morphism $\ats\colon S \to BG(S)$ defined by $s \mapsto \ats_{s}$.
Therefore, by \Cref{prop: direct-image}, the direct-image of $\ats $ is a functor
$\ats^{\ast}\colon BG(S)\catname{-sheaf} \to S\catname{-sheaf}$. We prove that the right-adjoint to $\mathcal{F}$ 
is the composition $\ats^{\ast} \mathcal{B}\colon \catnamed{G(S)}{espace} \to \catnamed{S}{sheaf}$.
That is, we have the following diagram where the top is left adjoint bottom.
\begin{equation*}
	\begin{tikzcd}[column sep=tiny]
	S\catname{-sheaf} \ar[rr, "\mathcal{F}"] & & \ar[dl, "\mathcal{B}"] G(S)\catname{-espace}   \\
				  & \ar[ul, "\ats^{\ast}"] BG(S)\catname{-sheaf}  & 
\end{tikzcd}
\end{equation*}

\begin{rem}
	In the étale groupoid-pseudogroup adjunction the functor taking completely prime filters is a right adjoint to
	taking open local bisections.  
	However, we will prove that the functor $\mathcal{F}$ taking completely prime
	filters on sheaves is a left adjoint. This is consistent 
	with the adjunction between sheaves and étale space in \cite[Sec. II.6]{sheaves}.
\end{rem}

We will prove the adjunction by proving the existence of a unit and a counit.
\begin{defn}[Unit]
 For each $(X,p)$ in $S$--\catname{sheaf},
define the function
$\eta_{X}\colon X \to \ats^{\ast}\mathcal{B} \mathcal{F}(X)$ by $\eta_{X}(x) = (U_{x}, p(x))$.
\end{defn}

We now prove that the unit is a well-defined natural transformation.

\begin{lem} \label{lem: first unit}
	The collection of functions $\eta_{X}\colon X \to \ats^{\ast}\mathcal{B} \mathcal{F}(X)$
	defines a natural transformation from the identity to $\ats^{\ast} \mathcal{B} \mathcal{F}$.
\end{lem}

\begin{proof}
	Let $(X,p)$ be a $S$-Sheaf. We first prove that $\eta_{X}$ is a morphism of $S$-Sheaves.
	(SM1) is immediate, since the support of $\ats^{\ast} \mathcal{B}\mathcal{F}(X)$ projects
	the second coordinate. It is enough to check
	that $\eta_{X}(x \cdot s) = \eta_{X}(x) \cdot s$, that is,
	\[
		(U_{x \cdot s}, p(x \cdot s)) = (U_{x} \star \ats_{s}, s^{-1}p(x)s).
	\]
	Note $U_{x} \star \ats_{s} \subseteq U_{x \cdot s}$ since for all
	$F \circ U \in U_{x} \star \ats_{s}$ we have $x \cdot s \in F \circ U$. For the reverse inclusion:
	let $F \in U_{x \cdot s}$ and denote $A \df \mathcal{F}(p)(F) \in \ats_{s^{-1}p(x)s}$.
	By upward closure $s^{-1}s \in A$,. Hence, $(As^{-1})^{\uparrow}$ and $(sA)^{\uparrow}$ are
	completely prime filters in $G(S)$
	such that $\mathcal{F}(p)(F) = A = (As^{-1})^{\uparrow} \circ (sA)^{\uparrow}$ and it follows that
	\[
		F = F \circ  \mathcal{F}(p)(F) = F \circ  A = (F \circ  (As^{-1})^{\uparrow}) \circ (sA)^{\uparrow}
	.\]
	Since $x \cdot s \in F$ and $s^{-1} \in (As^{-1})^{\uparrow}$, 
	then $x \cdot ss^{-1} \in F \circ (As^{-1})^{\uparrow}$. Hence,
	$F \circ (As^{-1})^{\uparrow} \in U_{x}$ and $(sA)^{\uparrow}\in \ats_{s}$
	so $F \in U_{x} \star \ats_{s}$.

	To show naturality, let $\alpha\colon (X,p) \to (Y,q)$ be a morphism of $S$-Sheaves.  By \Cref{rem: alpha local},  $\mathcal{F}(\alpha)$ is a local homeomorphism
	and $\mathcal{F}(\alpha)(U_{x}) = U_{\alpha(x)}$ for all $x \in X$.  Hence,
	\[
		(\mathcal{F}(\alpha)(U_{x}),p(x)) = (U_{\alpha(x)}, q \alpha(x))
	.\]
\end{proof}

We now define a counit map. Let $(\mathcal{X},\rho)$ be a $G(S)$-espace.
The following diagram is provided to understand the construction of $\ats^{\ast} \mathcal{B}(\mathcal{X})$
\begin{equation} \label{fig: pullback}
	\begin{tikzcd}
		\ats^{\ast} \mathcal{B}(\mathcal{X}) \ar[d, "\ats^{\ast}\mathcal{B}(\rho)"'] \ar[r] & \mathcal{B}(\mathcal{X}) \ar[d, "\mathcal{B}(\rho)"] \\
		E(S) \ar[r, "\ats|_{E(S)}"] & \Omega( G_0(S))
	\end{tikzcd}
.\end{equation}

 For each $x \in \mathcal{X}$, denote the set
\[
	K_{x} = \{(V,f) \in \ats^{\ast}\mathcal{B}(\mathcal{X}) : x \in V, f \in \rho(x)\} .
\]

\begin{lem}
	 The set $K_{x}$ is a completely prime filter of $\ats^{\ast} \mathcal{B}(\mathcal{X})$ for any $x \in \mathcal{X}$.
\end{lem}

\begin{proof}
	Let $(V,f) \in K_{x}$ and $(W,g) \geq (V,f)$. Then, by \Cref{prop: direct-image}
	$x \in V \subseteq W$ and $g \geq f \in \rho(x)$. The set $K_{x}$ is upward-closed.
	Let $(V,f),(W,g) \in K_{x}$. Then, $x \in V \cap W$ and, since $\ats|_{E(S)}$ is surjective,
	$\rho(V \cap W) = \ats_{h} \subseteq \ats_{f}, \ats_{g}$ for some
	$h \in E(S)$. It follows that 
	$\ats_{h} = \ats_{fgh}$ and $\rho(x) \in \ats_{fgh}$ so $(V \cap W, fgh) \in K_{x}$. 
	Therefore, $K_{x}$ is downward-directed.
	Let
	\[
		\bigvee_{i \in  I} (U_{i}, e_{i}) = (\bigvee_{i \in  I} U_{i}, \bigvee_{i \in  I} e_{i}) \in K_{x}.
	\]
	Then, $x \in U_{k}$ for some $k \in I$ and $\rho(x) \in \rho(U_{k}) = \ats_{e_{k}}$ implying $e_{k} \in \rho(x)$. 
	Hence, $K_{x}$ is completely prime.
\end{proof}

\begin{lem} \label{lem: K iso}
	The map $K\colon \mathcal{X} \to 
	\mathcal{F}\ats^{\ast} \mathcal{B}(\mathcal{X}) $, defined by $x \mapsto K_{x}$, is
	an isomorphism of $G(S)$-espaces.
\end{lem}

\begin{proof}
	We show that $\mathcal{F}\ats^{\ast} \mathcal{B}(\rho)(K_{x}) = \rho(x)$ for all $x \in \mathcal{X}$.
	By definition,
	\[
		\mathcal{F}\ats^{\ast}\mathcal{B}(\rho)(K_{x}) = \{f : (V,f) \in K_{x} \}^{\uparrow} \subseteq \rho(x)
	.\]
	Let $h \in \rho(x)$. Then, since $\rho $ is a local homeomorphism, there exists an open local section $V$ containing
	$x$. Moreover, since $\rho $ is open, $\rho(V) = \ats_{f}$ for some $f \in E(S)$, and $\rho(x) \in \ats_{f} \cap \ats_{h} = \ats_{fh}$. Since
	$V \cap \rho^{-1}(\ats_{h}) $ is an open local section then $(V \cap \rho^{-1}(\ats_{h}), fh) \in K_{x}$
	and $h \in \mathcal{F}\ats^{\ast}\mathcal{B}(\rho)(K_{x})$. Hence, (GM2) is satisfied.

	We show that $K_{x \cdot A} = K_{x} \circ A$ for all $\rho(x) = \mathbf{r}(A)
	.$
	Note that $\mathcal{F}\ats^{\ast} \mathcal{B}(\rho )(K_{x} \circ A) = \mathbf{d}(A)$ and, as proved before, 
	$\mathcal{F}\ats^{\ast} \mathcal{B}(\rho )(K_{x \cdot A}) = \rho(x \cdot A) = \mathbf{d}(A)$. So it's enough to 
	show that $K_{x \cdot A} $ and $K_{x} \circ A$ belong to a common local section of $\mathcal{F} \ats^{\ast }
	\mathcal{B}(\mathcal{X})$. 
	\[
		K_{x } \circ A = \{(V,f) \cdot s: x \in V, f\in \rho(x), s \in A \}^{\uparrow}
		= \{(V \star \ats_{s}, s^{-1}fs): x \in V, f\in \rho(x), s \in A\}^{\uparrow}
	.\]
	Let $(V \star \ats_{s}, s^{-1}fs) \in K_{x} \circ A$. Then, since $\rho(x) = \mathbf{r}(A)$, it follows that
	$x \cdot A \in V \star \ats_{s}$ and
	\[
		s^{-1}fs \in A^{-1} \circ  \rho(x) \circ  A = A^{-1} \circ  \mathbf{r}(A) \circ  A = \mathbf{d}(A) = \rho(x \cdot A).
	\]
	Therefore,  $(V \star \ats_{s}, s^{-1}fs) \in K_{x \cdot A}$, and so $K_{x} \circ  A$ and $K_{x \cdot A}$ both belong
	to $U_{(V \star \ats_{s}, s^{-1}fs)}$ an open local section of $\mathcal{F}\ats^{\ast} \mathcal{B}(\mathcal{X})$.
	We've proved that $K$ satisfies (GM1).
	To show continuity it is enough to show that the inverse image of a basic open set is open.
	We claim that $K^{-1}(U_{(U,e)}) = U$ for all $(U,e) \in \ats^{\ast}\mathcal{B}(\mathcal{X})$.
	Fix $(U,e) \in \ats^{\ast}\mathcal{B}(\mathcal{X})$. By definition,
	$\rho(U) = \ats_{e}$ and hence $e \in \rho(x)$ for all $x \in U$.
	This implies that $x \in U$ if and only if $(U,e) \in K_{x}$, proving the claim.
	This shows $K$ is a morphism of $G(S)$-espaces, now we prove it is an isomorphism.

	To show the map is injective: let $x,y \in \mathcal{X}$ such that $K_{x} = K_{y}$. Then, $\rho(x) = \rho(y)$
	and since $K_{x}$ is non-empty there exists $(V,f) \in K_{x} = K_{y}$. Therefore, $x,y \in V$ 
	an open local section and hence $x = y$.
	To show $K$ is surjective:
	let $F \in \mathcal{F}\ats^{\ast}\mathcal{B}(\mathcal{X})$ and take $(U,e) \in F$.
	Since $\ats^{\ast}\mathcal{B}(\rho)(U,e) = e$ then
	$B \df \mathcal{F}\ats^{\ast}\mathcal{B}(\rho)(F) \in \ats_{e}$.
	By definition of the direct-image functor
	$\mathcal{B}(\rho)(U)  =  \ats_{e}$. Hence, $B \in \mathcal{B}(\rho)(U)$ and, since
	$U$ is a local section of $\rho $,
	there exists a unique $x_{F} \in U$ such that
	$\rho(x_{F}) = B$. 
	Note that $K_{x_{F}}$ and $F$ are both in $U_{(U,e)}$ as $x_{F} \in U$ and $\rho(x_{F}) \in \ats_{e}$ .
	Moreover,
	\[
		\mathcal{F}\ats^{\ast} \mathcal{B}(\rho)(K_{x_{F}}) = \rho(x_{F}) = B =
		\mathcal{F}\ats^{\ast} \mathcal{B}(\rho)(F).
	\]
	Therefore, since $U_{(U,e)} $ is a local section of $\mathcal{F}\ats^{\ast} \mathcal{B}(\rho)$, $F = K_{x_{F}}$.

	By \Cref{lem: homeo triangle}, $K$ must be a local homeomorphism and is therefore
	an open map. Being continuous, open, and bijective is equivalent to being a homeomorphism.
	Therefore, $K$ defines an isomorphism of $G(S)$-espaces.
\end{proof}

\begin{defn}[Counit]
	For each $( \mathcal{X}, \rho)$ in \catnamed{G(S)}{espace}, define the function
 $\epsilon_{\mathcal{X}}\colon \mathcal{F} \ats^{\ast} \mathcal{B}(\mathcal{X}) \to \mathcal{X}$ to be the inverse
 of $K$, that is $\epsilon_{\mathcal{X}}(K_{x}) = x$.
\end{defn}

By \Cref{lem: K iso}, $\epsilon_{\mathcal{X}}$ is an isomorphism in \catnamed{G(S)}{espace}, so
to prove that the counit is a natural isomorphism it is enough to show naturality.

\begin{lem} \label{lem: counit}
	The function $\epsilon_{\mathcal{X}}$ defines a natural isomorphism from $\mathcal{F} \ats^{\ast} \mathcal{B}$ to the identity.
\end{lem}

\begin{proof}
	 Let $\alpha\colon (\mathcal{X}, \tau) \to (\mathcal{Y}, \rho)$ be a morphism of $G(S)$-espaces and let
	 \[
		 \hat{\alpha } = \mathcal{F} \ats^{\ast}\mathcal{B}(\alpha)\colon \mathcal{F} \ats^{\ast}\mathcal{B}(\mathcal{X}) \to \mathcal{F} \ats^{\ast}\mathcal{B}(\mathcal{Y})
	 \]
	 be the
	induced map. Then, it is enough to show that $\hat{\alpha}(K_{x}) = K_{\alpha(x)}$. Note that
	applying $\mathcal{F}\ats^{\ast} \mathcal{B}(\rho)$ 
	\[
		\mathcal{F}\ats^{\ast} \mathcal{B}(\rho) \hat{\alpha}(K_{x})
		= \mathcal{F}\ats^{\ast} \mathcal{B}(\tau)(K_{x}) 
		= \tau(x) = \rho \alpha(x) =  \mathcal{F}\ats^{\ast} \mathcal{B}(\rho)(K_{\alpha(x)})
	.\]
	Hence, it is enough to show that $\hat{\alpha }(K_{x})$ and $K_{\alpha(x)}$ both belong to a common
	local section.
	Let $(V,f) \in K_{x}$ then, by definition, $(\alpha(V), f) \in \hat{\alpha }(K_{x})$. Moreover,
	$\alpha(x) \in \alpha(V)$ and $f \in \tau(x) = \rho \alpha(x)$ implies $(\alpha(V), f) \in K_{\alpha(x)}$.
	Hence, $\hat{\alpha}(K_{x}) $ and $ K_{\alpha(x)}$ both belong to $U_{(\alpha(V),f)}$.
\end{proof}

We are now ready to prove the adjunction.

\begin{thm}
	Let $S$ be a pseudogroup.
	The functor $\mathcal{F}\colon S\catname{-sheaf}\to G(S)\catname{-espace}$ is left adjoint to the functor 
	$\ats^{\ast} \mathcal{B}\colon G(S)\catname{-espace} \to S\catname{-sheaf}$.
\end{thm}

\begin{proof}
	To prove the theorem it is enough to
	show that $\epsilon_{\mathcal{F}(X)} \mathcal{F}( \eta_{X})$ and
	$\ats^{\ast}\mathcal{B}(\epsilon_{\mathcal{X}}) \eta_{\ats^{\ast}\mathcal{B}}$
are each the identity.
	Let $(X,p) $ be in $S$--\catname{sheaf} and $F \in \mathcal{F}(X)$. We prove that
	\[
		(\epsilon_{\mathcal{F}(X)} \mathcal{F}( \eta_{X}))(F) = F
	.\]
	Denote
	\[
		F' \df \mathcal{F}(\eta_{X})(F) = \{(U_{x}, p(x)) : x \in F\}^{\uparrow} \in \mathcal{F} \ats^{\ast}\mathcal{B}
		\mathcal{F}(X)
	.\]
	It is enough to show that $K_{F} = F'$.
	By (GM2)
	\[
		\mathcal{F}\ats^{\ast}\mathcal{B} \mathcal{F}(p) \circ \mathcal{F}(\eta_{X})(F) = \mathcal{F}(p)(F),
	\]
	and from the proof of \Cref{lem: K iso}
	\[
		\mathcal{F}\ats^{\ast}\mathcal{B} \mathcal{F}(p)(K_{F}) = \mathcal{F}(p)(F)
	.\]
	Hence, it is enough to show that $F'$ and $K_{F}$ contain a common
	element, as this implies they will be in a common local section.
	Note that
	\[
		K_{F} = \{ (V,f) \in \ats^{\ast} \mathcal{B} \mathcal{F}(X): F \in V, f \in \mathcal{F}(p)(F)\}.
	\]
	Let $x \in F$. Then, $F \in U_{x}$ and $p(x) \in \mathcal{F}(p)(F)$. Moreover,
	by \Cref{lem: local}, $\mathcal{F}(p)(U_{x}) = \ats_{p(x)}$.
	Therefore, $(U_{x}, p(x)) \in K_{F}$ and $F'$.

	We now prove the other identity. Fix $(\mathcal{X}, \rho)$ a $G(S)$-espace, we must show that,
	for any $(U,e) \in \ats^{\ast}\mathcal{B}(\mathcal{X})$,
	 \[
		 (U,e) = \ats^{\ast}\mathcal{B}(\epsilon_{\mathcal{X}}) \eta_{\ats^{\ast}\mathcal{B}(\mathcal{X})}(U,e)
	 .\]
	 Since $\eta_{\ats^{\ast}\mathcal{B}(\mathcal{X})}(U,e) = (U_{(U,e)}, e)$  it is enough to show that
	 \[
	 	\mathcal{B}(\epsilon_{\mathcal{X}})(U_{(U,e)}) = U
	 .\]
	 This is the identity $K^{-1}(U_{(U,e)}) = U$ which we proved when showing
	 continuity of $K$ in \Cref{lem: K iso}.
\end{proof}

Since, by \Cref{lem: counit}, the counit is a natural isomorphism, we have the following corollary.

\begin{cor}
	$\ats^{\ast} \mathcal{B}$ is a fully faithful functor. 
\end{cor}

\section{The functor $\mathcal{B}$ is a right adjoint} \label{section: B right adjoin}

Let $G$ be an étale groupoid. We prove that $\mathcal{B}\colon G\catname{-espace} \to B(G)\catname{-sheaf}$ is a right adjoint.
As in \Cref{section: F left adjoint}, the functor $\mathcal{F}\colon B(G)\catname{-sheaf} \to GB(G)\catname{-espace}$
forms part of the left adjoint.
From the adjunction of \Cref{thm: LawLenz}, the unit map is a continuous covering functor $\mathcal{N}\colon G
\to GB(G) $ defined by $g \mapsto \mathcal{N}_{g}$. Therefore, by \Cref{prop: groupoid induced} the
pullback of $ \mathcal{N}$ is the functor $ \mathcal{N}^{\ast}\colon \catnamed{GB(G)}{espace} \to 
\catnamed{G}{espace}$. We prove that the left adjoint of $\mathcal{B}$ is the composition of functors
$\mathcal{N}^{\ast} \mathcal{F}\colon \catnamed{B(G)}{sheaf} \to  \catnamed{G}{espace}$.
That is,  we have the following diagram where the top is left adjoint to the bottom.
\begin{equation*}
	\begin{tikzcd}[column sep=tiny]
	  & \ar[dl, "\mathcal{N}^{\ast}"'] GB(G)\catname{-espace} & \\
				     G\catname{-espace} \ar[rr, "\mathcal{B}"] & & B(G)\catname{-sheaf} 
				  \ar[ul, "\mathcal{F}"']
\end{tikzcd}
\end{equation*}
Once again, we prove this is an adjunction by defining a unit and counit.
Let $(X,p)$ be in \catnamed{B(G)}{sheaf}
The diagram for constructing the pullback $ \mathcal{N}^{\ast} \mathcal{F}(X)$  is 
\[
	\begin{tikzcd}
		\mathcal{N}^{\ast} \mathcal{F}(X) \ar[r] \ar[d, "\mathcal{N}^{\ast} \mathcal{F}(p)"'] & \mathcal{F}(X) \ar[d, "\mathcal{F}(p)"] \\
		G_0 \ar[r, "\mathcal{N}|_{G_0}"] & G_0(B(G))
	\end{tikzcd}
\]
where $\mathcal{N}^{\ast}\mathcal{F}(p)$ is the projection of the second coordinate.
We denote the set
\[
	U \times_{\mathcal{N}} V = \{(F, e): \mathcal{F}(p)(F) = \mathcal{N}(e), F \in U, e \in V\}
\]
for each $V \in \Omega(G_0)$ and $U \in \mathcal{B} \mathcal{F}(X)$. Note that since
$U $ is a local section of $ \mathcal{F}(p)$ then $U \times_{\mathcal{N}} V$ is a local section of $\mathcal{N}^{\ast} \mathcal{F}(X)$.

\begin{defn}[Unit]
	Let $(X,p)$ be in \catnamed{B(G)}{sheaf}. Define the unit to be the function
	$\gamma_{X}\colon X \to \mathcal{B} \mathcal{N}^{\ast} \mathcal{F}(X)$ taking $x \mapsto U_{x} \times_{\mathcal{N}}  p(x)$.

\end{defn}

\begin{lem} \label{lem: basis}
	Let $(X,p)$ be in $B(G)$--\catname{sheaf}. Then, the set
	\[
		\{ \gamma_{X}(x) : x \in X\}
	\]
	forms a basis for $\mathcal{N}^{\ast } \mathcal{F}(X)$.
\end{lem}

\begin{proof}
	If $(F,e) \in \mathcal{N}^{\ast} \mathcal{F}(X)$ then
	there exists  $x \in F$ and $p(x) \in \mathcal{N}_{e}$. Hence, $e \in p(x)$ and
	$(F,e) \in \gamma_{X}(x)$. So the sets form a cover. Let $x,y \in X$ and
	$(F',f) $ be in the intersection $ \gamma_{X}(x) \cap \gamma_{X}(y)$. Then,
	$x$ and $y $ are in $F'$ and by downward-directed there exists $z \leq x,y $ in $F'$.
	Moreover, since $p(z) \in \mathcal{F}(p)(F') = \mathcal{N}_{f}$ then
	$(F',f) \in \gamma_{X}(z) \subseteq \gamma_{X}(x) \cap \gamma_{X}(y)$.
\end{proof}

We now prove that the collection of $\gamma_{X}$ forms a well-defined natural transformation.

\begin{lem}
	$\gamma $ is a natural transformation from the identity to $\mathcal{B} \mathcal{N}^{\ast}\mathcal{F}$
\end{lem}

\begin{proof}
	Let $(X,p)$ be in $B(G)$--\catname{sheaf}. We start by proving that $\gamma_{X}$ is a morphism of $B(G)$-sheaves.
	We show that  that 
	the following diagram commutes:
	\[
	\begin{tikzcd}
	X \ar[rr, "\gamma"] \ar[dr, "p"'] & & \mathcal{B}\mathcal{N}^{*}\mathcal{F}(X) 
	\ar[dl, "\mathcal{B}\mathcal{N}^{*}\mathcal{F}(p)"] \\
	& \Omega(G_0) &
	\end{tikzcd}
	   \]
	Or equivalently, that $\mathcal{B}\mathcal{N}^{*}\mathcal{F}(p)(U_x \times_{\mathcal{N}} p(x)) = p(x)$ for all $x \in X$.
	The inclusion
	\[
		\mathcal{B}\mathcal{N}^{*}\mathcal{F}(p)(\gamma(x)) \subseteq p(x)
	\]
	follows directly
	from the definition of $\mathcal{B}\mathcal{N}^{*}\mathcal{F}(p)$ being the image of the projection in the second coordinate.
	For the reverse inclusion, let $e \in p(x)$. Since $p(x) \in \mathcal{N}_{e}$ and $U_{x}$ is a local section 
	with $\mathcal{F}(p)(U_{x}) = \ats_{p(x)}$,
	there exists a unique $F \in U_{x}$ such that $\mathcal{F}(p)(F) = \mathcal{N}_{e}$.
	Hence, $(F,e) \in \gamma(x)$ and so $e \in \mathcal{B}\mathcal{N}^{*}\mathcal{F}(p)(\gamma(x))$. 
	Therefore, both inclusions hold and $\mathcal{B}\mathcal{N}^{*}\mathcal{F}(p) \circ \gamma = p$.

	It remains to show $\gamma $ satisfies (SM2). That is,
	for all $x \in X$ and $U \in B(G)$,
	\[
	(U_x \times_{\mathcal{N}} p(x)) \star U = 
	\gamma(x) \star U = \gamma(x \cdot U) = 
	U_{x \cdot U} \times_{\mathcal{N}} p(x \cdot U).
	\]
	Unpacking the left-hand side using the action of $B(G)$ on $\mathcal{B}\mathcal{N}^{\ast}\mathcal{F}(X)$:
	\[
	\gamma(x) \star U 
	= \{(F, e) \cdot g : (F,e) \in \gamma(x),\; g \in U,\; \mathbf{r}(g) = e\}.
	\]
	Let $(F, e) \cdot g \in \gamma(x) \star U$. Then 
	$(F, e) \cdot g = (F \circ  \mathcal{N}_g,\, \mathbf{d}(g)),$ where $\mathcal{N}_g$
	denotes the filter of open local bisections of $G$ containing $g$.
	Since $U \in \mathcal{N}_g$, it follows that $F \circ  \mathcal{N}_g = (F \cdot U)^\uparrow$. Then,
	$F \in U_x$ implies $F \circ \mathcal{N}_g \in U_{x \cdot U}$.
	Moreover,
	\[
	\mathbf{d}(g) = g^{-1} e g \in U^{-1}p(x)U = p(x \cdot U).
	\]
	Hence, $(F \circ \mathcal{N}_g, \mathbf{d}(g)) \in 
	U_{x \cdot U} \times_{\mathcal{N}} p(x \cdot U) = \gamma(x \cdot U)$.
	For the reverse inclusion. Let $(A,e) \in U_{x \cdot U} \times_{\mathcal{N}} p(x \cdot U)$.
	Since $e \in p(x \cdot U) = U^{-1}p(x)U$ there exists
	$g \in U$ such that $e = \mathbf{d}(g)$ and $\mathbf{r}(g) \in p(x)$.
	Then, $\mathcal{F}(p)(A) = \mathbf{r}(\mathcal{N}_{g^{-1}})$ and define
	$B \coloneq A \circ \mathcal{N}_{g^{-1}} \in \mathcal{F}(X)$. Since $g^{-1} \in U^{-1}$,  then
	$B = \{a \cdot U^{-1} : a \in A\}^{\uparrow} $ and $B \in U_{x}$ as $x \cdot U \in A$.
	Since $\mathcal{F}(p)$ is the anchor map then
	\[
		\mathcal{F}(p)(B) = (A \circ \mathcal{N}_{g^{-1}}) = \mathbf{d}(\mathcal{N}_{g^{-1}}) = \mathcal{N}_{\mathbf{r}(g)}.
	\]
	Therefore,
	$(B, \mathbf{r}(g)) \in \gamma(x)$ and
	\[
	(B, \mathbf{r}(g)) \cdot g  = (A \circ \mathcal{N}_{g^{-1}g}, \mathbf{d}(g)) = (A \circ \mathcal{N}_{\mathbf{d}(g)}, e) = (A,e)
	.\]
	Hence, $(A,e) \in \gamma(x) \star U$.

	Showing naturality is equivalent to showing
	\[
		\gamma_{Y} \alpha = \mathcal{B} \mathcal{N}^{\ast} \mathcal{F}(\alpha) \gamma_{X}
	\]
	for every morphism of $B(G)$-sheaves
	$\alpha\colon (X,p) \to (Y,q)$.
	Let $x \in X$ and denote $\mathcal{B} \mathcal{N}^{\ast} \mathcal{F}(\alpha)$ by  $\hat{\alpha}$. Then,
	\[
		\hat{\alpha } \gamma_{X}(x) = \hat{\alpha}(U_{x} \times_{\mathcal{N}} p(x))
		= (\mathcal{F}(\alpha)(U_{x}) \times_{\mathcal{N}} p(x)) = (U_{\alpha(x)} \times_{\mathcal{N}} p(x)) = \gamma_{Y}\alpha(x)
	\]
	follows from \Cref{rem: alpha local}.
\end{proof}

We will now define a counit of the adjunction.
Let $(\mathcal{X}, \rho) $ be a $G$-espace and define $N_{x}$ to be the set of all local sections of
$\rho$ containing $x \in \mathcal{X}$.

\begin{lem} \label{lem: N filter} 
	 Let $x \in \mathcal{X}$. Then, $N_{x}$ is a completely prime filter of
	$\mathcal{B}(\mathcal{X}) $ and $\mathcal{F} \mathcal{B}(\rho)(N_{x}) = \mathcal{N}_{\rho(x)}$.
\end{lem}

\begin{proof}
	First we show that $N_{x}$ is a completely
	prime filter of $\mathcal{B}(\mathcal{X})$. $N_{x}$ is non-empty since $\rho $ is a local homeomorphism so there 
	exists an open local section containing $x$. The properties of being downward-directed, upward-closed,
	and completely prime are immediate from the definition. 
	Moreover, it follows that $\mathcal{F}\mathcal{B}(\rho)(N_{x}) \subseteq \mathcal{N}_{\rho(x)}$.
	For the other inclusion, if $U \in \Omega(G_0)$ and contains $\rho(x)$
	then there exists an open local section $V \subseteq \rho^{-1}(U)$ containing $x$. Therefore,
	$\mathcal{F}\mathcal{B}(\rho)(N_{x}) = \mathcal{N}_{\rho(x)}$.
\end{proof}

Define the map $\sigma\colon \mathcal{X} \to  \mathcal{N}^{\ast} \mathcal{F}\mathcal{B}(\mathcal{X})$ 
by $\sigma(x) = (N_{x}, \rho(x))$. Note, $\sigma $ is a well-defined function by \Cref{lem: N filter}.

\begin{lem} \label{lem: sigma iso}
	Let $(\mathcal{X}, \rho)$ be in \catnamed{G}{espace}. Then, $\sigma\colon \mathcal{X} \to  \mathcal{N}^{\ast} \mathcal{F}\mathcal{B}(\mathcal{X})$ is an isomorphism of $G$-espaces.
\end{lem}

\begin{proof}
	We prove that $\sigma $ is injective. Suppose that
	$\sigma(x) = \sigma(y)$ for some $x,y \in \mathcal{X}$. Then, $\rho(x) = \rho(y)$ and $N_{x} = N_{y}$.
	Let $U \in N_{x} = N_{y}$. Then, $U$ is an open local section containing $x $ and $y$. Hence,
	$x = y$.
	To prove surjectivity, let
	$(F,e) \in \mathcal{N}^{\ast} \mathcal{F} \mathcal{B}( \mathcal{X})$.
	Then, since $\mathcal{F} \mathcal{B}(\rho)(F) = \mathcal{N}_{e}$, there exists an
	$x \in \mathcal{X}$ such that, for all $U \in F$, $x$ is the unique element in $U$ with 
	$\rho(x) = e$.
	Moreover, $\mathcal{F}\mathcal{B}(\rho)(N_{x}) = \mathcal{N}_{e}$ and if $W \in F$  then $x \in W$ 
	and so $W \in N_{x}$. Since $N_{x}, F \in \ats_{W}$, a local section, and they agree under $\mathcal{F} \mathcal{B}(\rho)$
	then $N_{x} = F$.
	Hence, $\sigma(x) = (N_{x}, \rho(x)) = (F,e)$. 
	We've shown that $\sigma $ is a bijection, we must now prove it is a homeomorphism and satisfies  (GM1) and (GM2).
	
	Note that (GM2) is immediate as the support $ \mathcal{N}^{\ast } \mathcal{F} \mathcal{B }(\rho) $ is projection of the
	second coordinate.
	Proving (GM1) is equivalent to proving that, for all $\mathbf{r}(g) = \rho(x)$, \[
		(N_{x \cdot g}, \mathbf{d}(g)) = (N_{x}, \rho(x)) \cdot g
	.\]
	Since, $(N_{x}, \rho(x)) \cdot g = (N_{x} \circ \mathcal{N}_{g}, \mathbf{d}(g))$, it is 
	enough to show that $N_{x \cdot g}$ and $N_{x} \circ \mathcal{N}_{g}$ are not disjoint.
	Note that \[
		N_{x} \circ \mathcal{N}_{g} = \{U \star V: x \in U, g \in V\}^{\uparrow}
	.\]
	Since the filter is non-empty, let $U \star V \in N_{x} \circ \mathcal{N}_{g}$. Then, as $\mathbf{r}(g) = \rho(x)$ 
	it follows that $x \cdot g \in U \star V$ and $U \star V \in N_{x \cdot g}$. 

	To show $\sigma$ is continuous it is enough to show it is continuous on the basis. Note that
	$\mathcal{N}^{\ast} \mathcal{F}\mathcal{B}(\mathcal{X})$ has a basis consisting of elements of the form 
	$U_{W} \times_{\mathcal{N} } V$ for
	$V $ open in $G_0$ and $W \in \mathcal{B}(\mathcal{X})$.
	 We claim that
	\[
		\sigma^{-1}(U_{W} \times_{\mathcal{N}} V) = W \cap \rho^{-1}(V).
	\]
	Let $\sigma(x) = (N_{x}, \rho(x)) \in U_{W} \times_{\mathcal{N}} V$. Immediately,
	$x \in W$, since $W \in N_{x}$, and $\rho(x) \in V$ so $x \in \rho^{-1}(V)$.
	For the reverse inclusion, let $x \in W \cap \rho^{-1}(V)$.
	Then,  $W \in N_{x}$ and $\rho(x) \in V$. 

	Note that for any open local section $W$ of $\mathcal{X}$,
	\[
		\sigma(W) = U_{W} \times_{\mathcal{N}} \rho(W)
	.\] Hence, $\sigma $ is also open.
	We've shown that $\sigma $ is an open, continuous, bijective, map satisfying (GM1) and (GM2), so it is an isomorphism
	of $G$-espaces.

\end{proof}

\begin{defn}[counit]
	Let $( \mathcal{X}, \rho)$ be in \catnamed{G}{espace}. Define the counit
$\delta_{\mathcal{X}}\colon \mathcal{N}^{\ast} \mathcal{F} \mathcal{B}( \mathcal{X}) \to \mathcal{X}$ to be the inverse
of the isomorphism $\sigma$, that is
$\delta_{\mathcal{X}}(N_{x},\rho(x)) = x$.  
\end{defn}

By \Cref{lem: sigma iso}, the counit map $\delta_{\mathcal{X}}$ is an isomorphism, we now prove the collection
of all $\delta $ forms a natural transformation.

\begin{lem} \label{lem: counit is iso}
	The function $\delta$ defines a natural isomorphism from $\mathcal{N}^{\ast} \mathcal{F} \mathcal{B}$ to the identity.
\end{lem}

\begin{proof}
	Let $\alpha\colon (\mathcal{X}, \tau) \to (\mathcal{Y}, \rho)$ be a morphism of $G$-espaces. Denote
	$\hat{\alpha } = \mathcal{N}^{\ast}\mathcal{F}\mathcal{B}(\alpha)$.
	To show naturality one must show that
	\[
		\hat{\alpha }(N_{x}, \tau(x)) = (N_{\alpha(x) }, \rho \alpha(x)),
	\] for all $x \in \mathcal{X}$.
	Since, $\tau = \rho \alpha $ it is enough to show that $\mathcal{F} \mathcal{B}(\alpha)(N_{x}) = N_{\alpha(x)}$.
	One can see immediately that $\mathcal{F} \mathcal{B}(\alpha)(N_{x}) \subseteq N_{\alpha(x)}$.
	For the reverse inclusion: let $U \in N_{\alpha(x)}$. Then, $\alpha^{-1}(U) $ is an
	open set of $\mathcal{X}$ containing $x$.
	Hence, there exists an open local section $V \subseteq \alpha^{-1}(U) $ containing $x$.
	Then, $\alpha(V)$ is in $\mathcal{F}\mathcal{B }(\alpha)(N_{x})$ and therefore, by upward closure,
	$U \in \mathcal{F} \mathcal{B }(\alpha)(N_{x})$.
\end{proof}

We now prove the adjunction.

\begin{thm} \label{second adjunct}
	Let $G$ be an étale groupoid.
	The functor $\mathcal{B}\colon G\catname{-espace} \to B(G)\catname{-sheaf}$  is right adjoint to 
	$\mathcal{N}^{\ast} \mathcal{F}\colon 
	B(G)\catname{-sheaf} \to  G\catname{-espace}$.
\end{thm}

\begin{proof}
	We prove the adjunction by showing that $\mathcal{B}(\delta_{\mathcal{X}})  \gamma_{\mathcal{B}(\mathcal{X})}$
	and $\delta_{\mathcal{N}^{\ast} \mathcal{F}(X)} \mathcal{N}^{\ast} \mathcal{F}(\gamma_{X})$
	are identities.
Let $(\mathcal{X}, \rho)$ be a $G$-espace. Then,
	we first show that the following holds
	\[
		1_{\mathcal{B}(\mathcal{X})} = \mathcal{B}(\delta_{\mathcal{X}})  \gamma_{\mathcal{B}(\mathcal{X})}
	.\]
	Let $V \in \mathcal{B}(\mathcal{X})$. Then,
	\[
		\gamma_{\mathcal{B}(\mathcal{X})}(V) = U_{V} \times_{\mathcal{N}} \rho(V)
	\]
	and
	from the proof that $\sigma$ is an open map, $\sigma(V) = U_{V} \times_{\mathcal{N}} \rho(V)$.
	Therefore,
	\[
		\mathcal{B}(\delta_{\mathcal{X}})(U_{V} \times_{\mathcal{N}} \rho(V)) = V
	.\]
	We now prove the second identity:
	\[
		1_{\mathcal{N}^{\ast}\mathcal{F}(X)} = \delta_{\mathcal{N}^{\ast} \mathcal{F}(X)}
		\mathcal{N}^{\ast} \mathcal{F}(\gamma_{X})
	\]
	for $(X,p)$ a $B(G)$-sheaf.
	Let $(F,g) \in \mathcal{N}^{\ast} \mathcal{F}(X)$. Then,
	$\mathcal{N}^{\ast} \mathcal{F}(\gamma_{X})(F,g) = (\gamma_{X}(F)^{\uparrow},g)$, where
	\[
		\gamma_{X}(F)^{\uparrow} = \{V \in \mathcal{B}\mathcal{N}^{\ast} \mathcal{F}(X) :
		U_{x} \times_{\mathcal{N}} p(x) \subseteq V, x \in F\}
	.\]
	Note that $\delta_{\mathcal{N}^{\ast} \mathcal{F}(X)}(N_{(F,g)},g) = (F,g)$.
	Let $x \in F$. Then, $F \in U_{x}$ and $g \in p(x)$, since $\mathcal{F}(p)(F) = \mathcal{N}_{g}$.
	Therefore,
	 $(F,g) \in V$ for all $V \in \gamma_{X}(F)^{\uparrow}$ and 
	 $\gamma_{X}(F)^{\uparrow } \subseteq N_{(F,g)}$.
	 For the reverse inclusion, suppose that $V \in N_{(F,g)}$. Then, $(F,g) \in V$ 
	 and since $V$ is open, by \Cref{lem: basis}, there exists $x \in F$ such that
	 $\gamma_{X}(x) = U_{x} \times_{\mathcal{N}} p(x) \subseteq V$.
\end{proof}

Since the functor $\mathcal{B}$ is a right adjoint and the counit $\delta $ is an isomorphism we have the following corollary.
\begin{cor}
	The functor $\mathcal{B}$ is fully faithful. 
\end{cor}

\section{Equivalence of categories} \label{section: equivalence}

We now answer the question for which pseudogroups and étale groupoids
do the functors $\mathcal{F}$ and $\mathcal{B}$ give us an equivalence of categories.
In \cite[Corollary II.1.7]{johnstone1982stone} it is shown that the adjunction between frames and spaces restricts
to an equivalence of categories between spatial frames and sober spaces. This result is then generalised
in \cite{LawsonLenzPseudo}: 
a pseudogroup $S$ is said to be \emph{spatial} when the map $\ats\colon S \to BG(S)$ is an isomorphism and 
an étale groupoid $G$ is said to be \emph{sober} when the map $\mathcal{N}\colon G \to G(B(G))$ is a homeomorphism. 
It follows that the functors $G\colon \catname{PG}^{\op} \to \catname{Etale}$ and
$B\colon \catname{Etale} \to \catname{PG}^{\op}$ restrict to an equivalence between
spatial pseudogroups and sober étale groupoids. 

\begin{rem}
	For a pseudogroup to be spatial it is equivalent to requiring that $\ats_{s} = \ats_{t}$ if and only if $s = t$, by
	\cite[Proposition 2.9]{LawsonLenzPseudo}. By \Cref{lem: idempotents identified}, if $S$ is spatial
	then $\ats_{e} = \ats_{f}$ in  $\mathcal{F}(E(S))$ implies $e = f$ .
\end{rem}

\begin{lem} \label{lem: X spatial}
	Let $S$ be a spatial pseudogroup and $(X,p)$ an $S$-sheaf. Then, $U_{x} = U_{y}$ implies that $x = y$, for
	any $x,y \in X$.
\end{lem}

\begin{proof}
	Suppose there are $x,y \in X$ such that $U_{x} = U_{y} = U$.
	We first consider the case where $U$ is empty. By \Cref{lem: local},
	$\ats_{p(x)} = \mathcal{F}(p)(U) = \ats_{p(y)}$ are all empty.
Hence, $\ats_{p(x)} = \ats_{p(y)} =  \ats_{0}$ 
	and, since $S$ is spatial, $p(x) = p(y) = 0$. By uniqueness of the minimum element of $X$,
	$x = y = x_0$.

	Now consider the case where $U$ is non-empty. So there exists an element $F \in U$  and by downward-directed
	the set $ \Omega =  \{z : z \leq x,y \}$ is non-empty. Since all elements of $\Omega $ have a common upper bound
	they are all pairwise compatible. Let $a $ be the join $\bigvee \Omega$. By assumption
	$a \leq x,y $ and so $U_{a} \subseteq U$.
	By \Cref{lem: preserve joins}, $U_{ a } = \bigcup_{z \in \Omega } U_{z}$. Hence, as before
	if $F \in U$ then $F \in U_{z}$ for some $z \in \Omega $ and hence $F \in U_{a}$.
	We've shown that $U_{a } = U$. Applying $\mathcal{F}(p)$, by \Cref{lem: local}, we find
	\[
		\ats_{p(a)} = \ats_{p(x)} = \ats_{p(y)}.
	\]
	Since $S$ is spatial then $p(a) = p(x) = p(y)$. Moreover, since  $a \leq x,y $ then it implies that
	$a = x = y$.
\end{proof}

\begin{prop} \label{prop: spatial S}
	Let $S$ be a spatial pseudogroup. Then, for each $(X,p)$ in \catnamed{S}{sheaf}, the
	unit map $\eta_{X}\colon X \to  \ats^{\ast} \mathcal{B} \mathcal{F}(X)$ is an isomorphism.
\end{prop}

\begin{proof}
	Injectivity is immediate, by \Cref{lem: X spatial}, we prove that $\eta_{X}$ is surjective. Since $\mathcal{F}(X)$ has a
	basis of open local bisections $U_{x}$ for all $x \in U$ then for any $(U,e) \in \ats^{\ast}\mathcal{B} \mathcal{F}(X)$ 
	we can write $U = \bigcup_{i \in  I} U_{x_{i}}$. Since $U$ is an upper bound for all $U_{x_{i}}$,
	then all $U_{x_{i}}$ are pairwise compatible.
	Fix $k_1,k_2 \in I$ then, by \Cref{lem: first unit},
	\[
		U_{x_{k_1} \cdot p(x_{k_2})} = U_{x_{k_1}} \star \ats_{p(x_{k_2})}
		= U_{x_{k_2}} \star \ats_{p(x_{k_1})} = U_{x_{k_2} \cdot p(x_{k_1})}.
	\]
	Hence, by \Cref{lem: X spatial}, $x_{k_1}$ is compatible with $x_{k_2}$.
	Therefore, the join $x = \bigvee_{i \in  I} x_{i}$ exists in $X$.
	By \Cref{lem: morphism properties}, $\eta_{X}$ preserves compatible joins so
	\[
		\eta_{X}(x) = \bigvee_{i \in  I} \eta_{X}(x_{i}) = \bigvee_{i \in  I} (U_{x_{i}}, p(x_{i}))
		= (\bigcup_{i \in  I} U_{x_{i}}, p(\bigvee_{i \in  I} x_{i})) = (U, p(x)).
	\]
	By definition of pullback, 
	\[
		\ats_{e} = \mathcal{B}\mathcal{F}(p)(U) = \ats_{p(x)}
	.\]
	Since,  $\ats $ is a bijection, $p(x) = e$. Therefore, $\eta_{X}$ is surjective.
\end{proof}

\begin{prop} \label{prop: spatial G}
	Let $G$ be a sober étale groupoid. Then, for each $(X,p)$ in $B(G)$--\catname{sheaf}
	the unit map $\gamma_{X}\colon X \to \mathcal{B}\mathcal{N}^{\ast}\mathcal{F}(X)$ is an isomorphism.
\end{prop}

\begin{proof}
	We start by proving
	the claim that the projection $U_{x} \times_{\mathcal{N}} p(x) \to U_{x}$
	is surjective. Let $F \in U_{x}$. Then, $\mathcal{F}(p)(F) \in \ats_{p(x)}$. Since $G$ is sober
	there exists a unique $e \in G_0$ such that $\mathcal{N}_{e} = \mathcal{F}(p)(F)$. Hence, by definition,
	$e \in p(x)$ and the claim follows as $(F,e) \in U_{x} \times_{\mathcal{N}} p(x)$.
	Therefore, if $\gamma_X(x) = \gamma_X(y)$ then $U_{x} = U_{y}$ and, since $B(G)$ is spatial, then
	by \Cref{lem: X spatial} $x = y$.

	We now show that $\gamma_X $ is surjective. 	
	Let $V \in \mathcal{B}  \mathcal{N}^{\ast} \mathcal{F}(X)$. Then, by \Cref{lem: basis},
	$V = \bigcup_{i \in  I} \gamma_X(x_{i})$.
	Since $V$ is an upper bound for each of $\gamma_X(x_{i})$ they are pairwise compatible, and furthermore 
	$\mathcal{B}\mathcal{N}^{\ast}\mathcal{F}(p)( \gamma(x_{j})) = p(x_{j})$.
	Hence,
	for all $i,j \in I$ 
	\[
		U_{x_{i} \cdot p(x_{j})} \times_{\mathcal{N}} p(x_{i} \cdot p(x_{j}))
		= \gamma_X(x_{i}) \cdot p(x_{j}) = \gamma_X(x_{j}) \cdot p(x_{i}) = 
		U_{x_{j} \cdot p(x_{i})} \times_{\mathcal{N}} p(x_{j} \cdot p(x_{i}))
	.\]
	Using that the projection onto $U_{x}$ is surjective this implies that
	$U_{x_{i} \cdot p(x_{j})} = U_{x_{j} \cdot p(x_{i})}$ for all $i,j \in I$. Hence,
	by \Cref{lem: X spatial} all $x_{i}$ are pairwise compatible. We let $x = \bigvee_{i \in  I} x_{i}$ and,
	by \Cref{lem: morphism properties}, $\gamma_X(x) = \bigvee_{i \in  I} \gamma_X(x_{i}) = V$.
	This finishes the proof that $\gamma_X $ is bijective and hence an isomorphism.
\end{proof}

Using Propositions \ref{prop: spatial S} and \ref{prop: spatial G} we have the following result.

\begin{thm} \label{cor: espace iso}
	\quad
	\begin{enumerate}
	\item 
	Let $S$ be a spatial pseudogroup. Then, the functor $\mathcal{F}$ is an equivalence of categories from \catnamed{S}{sheaf} to
	\catnamed{G(S)}{espace}.
	\item 	
	Let $G$ be a sober étale groupoid.  Then, 
	the functor $\mathcal{B}$ is an equivalence of categories from \catnamed{G}{espace} to \catnamed{B(G)}{sheaf}.
	\end{enumerate}
\end{thm}

\section{Restricting to the coherent case } \label{section: coherent}

In \cite{LawsonLenzPseudo} an equivalence of categories is established between coherent pseudogroups and distributive inverse semigroups.
Then, using the fact that coherent pseudogroups are spatial, the adjunction in \Cref{thm: LawLenz} is specialised to an equivalence of
categories between distributive inverse semigroups and coherent étale groupoids.
In this section we 
recall distributive inverse semigroups and define the notion of \emph{compact sheaf} on them. We then show that the category of
compact sheaves over a distributive inverse semigroup is equivalent to the category of sheaves over the corresponding 
coherent pseudogroup. We use this to prove an equivalence with the category of étale spaces over the corresponding coherent groupoid.

An inverse semigroup is \emph{distributive} if it has joins of all finite 
compatible sets and composition distributes over finite joins which exist.
A \emph{distributive inverse semigroup homomorphism}
is a semigroup homomorphism that preserves finite compatible joins.
A distributive inverse semigroup such that the idempotents form a (generalised) Boolean algebra is known
as a \emph{Boolean inverse semigroup}, this was known as weakly Boolean in \cite{LawsonLenzPseudo}.
For a distributive inverse semigroup $T$ we say a subset $I \subseteq T$ is an \emph{ideal} if $I$ is a non-empty order-ideal (the set is downward closed) and 
it is compatible. An ideal $I$ is \emph{additive} if for any $s,t \in I$ then $ s \vee t \in I$.
Note that any ideal $I \subseteq T$ can be completed to the additive ideal $I^{\vee }$ by taking all possible finite joins.
We denote the set of all additive ideals of $T$ by $I(T)$.

\begin{lem}[{\cite[Proposition 3.1]{LawsonLenzPseudo}}]
	Let $T$ be a distributive inverse semigroup then $I(T)$ is a pseudogroup with respect to composition $IJ = \{ab:  a \in I, b \in J\}$.
	Moreover, the idempotents of $I(T)$ are all additive ideals contained in $E(T)$ and this construction is functorial.
\end{lem}

Let $S$ be a pseudogroup. We say an element $s \in S$ is \emph{finite} if for any compatible subset $X \subseteq S$ such that
$s \leq \bigvee X$ there exists a finite subset $Y \subseteq X$ such that $s \leq \bigvee Y$.
Denote the set of all finite elements of $S$ by $K(S)$.
A pseudogroup $S$ is said to be  \emph{coherent} if the set $K(S)$ forms a distributive inverse subsemigroup and every
element of $S $ is a join of finite elements. Hence, $K$ defines a functor from the category of coherent pseudogroups to the
category of distributive inverse semigroups.

\begin{lem}[{\cite[Proposition 3.5]{LawsonLenzPseudo}}] \label{lem: dist iso}
	Let $T$ be a distributive inverse semigroup. Then, there is an isomorphism $i\colon T \to K(I(T))$ defined by $t \mapsto t^{\downarrow}$
\end{lem}

Let  $T$ be a distributive inverse semigroup. A supported action $(X,p)$ of $T$ is called a \emph{compact sheaf action},
or $T$-Ksheaf for short, if 
for any finite set of pairwise right compatible elements their join exists. 

\begin{defn}
	Let $T$ be a distributive inverse semigroup. Define the category \catnamed{T}{Ksheaf} to
	be the full subcategory of \catnamed{T}{act} having objects all compact sheaf actions of $T$.
\end{defn}

The results \Cref{prop: properties of sheaf}, \Cref{lem: morphism joins}, \Cref{lem: dist}, \Cref{prop: direct-image} hold also
for the case when $S$ is a distributive inverse semigroup and $X$ is a compact sheaf, replacing arbitrary joins
by finite ones where needed. In particular, since $i\colon T \to  K(I(T))$ is an isomorphism of distributive inverse semigroups
then by the distributive analogue of \Cref{prop: direct-image}
there is an induced functor $i^{\ast}$ from \catnamed{K(I(T))}{Ksheaf} to \catnamed{T}{Ksheaf} which is also
an equivalence of categories.

\begin{ex}
	Let $X$ be a Hausdorff space and denote by $\mathcal{I}_{c}(X)$ the inverse subsemigroup
	of $\mathcal{I}(X)$ where the domain and range of each function is compact and open.
	By \cite[Proposition 4.4.8]{Wehrung2017} this is a Boolean inverse semigroup.
	Recall from \Cref{example: cont functions} the sheaf of continuous functions $\mathcal{C}(X)$.
	Let $\mathcal{C}_{c }(X) \subseteq \mathcal{C }(X)$ such that
	all $f \in C_{c }(X)$ have compact domain. Then, for any Hausdorff space $X$, $C_{c}(X)$ is a compact sheaf action
	of $\mathcal{I}_{c}(X)$, since
	only finite unions of compact spaces are necessarily compact.
\end{ex}

For the rest of this section let $S$ be a coherent pseudogroup and $T$ be a distributive inverse semigroup.
We extend the functors $K$ and $I$ from \cite{LawsonLenzPseudo} to functors
$$\mathcal{K}\colon \catnamed{S}{sheaf} \to \catnamed{K(S)}{Ksheaf} \ \mbox{ and } \
\mathcal{R}^a\colon \catnamed{T}{Ksheaf} \to \catnamed{I(T)}{sheaf}.$$
Then, we prove that
$\mathcal{R}^a $ and $i^{\ast} \mathcal{K} $ form an equivalence of categories: 
\[
	\begin{tikzcd}
		T\catname{-Ksheaf} \ar[rr, "\mathcal{R}^a"] & & I(T)\catname{-sheaf} \ar[dl, "\mathcal{K}"] \\
				  & K(I(T))\catname{-Ksheaf} \ar[ul, "i^{\ast}"] &
	\end{tikzcd}
.\]

Let $(X,p)$ be an $S$-sheaf. An element $x \in X$ is called \emph{finite} if $x \leq \bigvee_{i \in  I} x_{i}$ implies that $x \leq \bigvee_{j \in J}  x_{j}$ for $J$ a finite
subset of $I$. Denote the set of all finite elements of $X$ by $\mathcal{K}(X)$.

\begin{lem} \label{lem: px finite}
	Let $x \in X$. Then, 
	 $p(x)$ is finite if and only if $x$ is finite.
\end{lem}

\begin{proof}
	First, assume $p(x)$ is finite.
	Suppose $x \leq \bigvee_{i \in  I} x_{i}$. Then, by \Cref{prop: properties of sheaf}, $p(x) \leq \bigvee_{i \in  I} p(x_{i})$ hence there
	exists a finite subset $J \subseteq I$ such that $p(x) \leq \bigvee_{j \in J} p(x_{j})$.
	Then,
	\[
		x \leq x \cdot \bigvee_{j \in J} p(x_{j}) = \bigvee_{j \in J}  x \cdot p(x_{j}) =
		\bigvee_{j \in J} (x_{j} \cdot p(x)) \leq \bigvee_{j \in J} x_{j}
	.\]
	Now, assume $x$ is finite.
	Suppose that $p(x) \leq \bigvee_{i \in  I} t_{i}$. Then, by \Cref{prop: properties of sheaf}
	\[
		x = x \cdot \bigvee_{i \in  I} t_{i} = \bigvee_{i \in  I} x \cdot t_{i}.
	\]
	Since $x$ is finite then there exists a finite subset $J \subseteq I$ such that $x \leq \bigvee_{j \in J} x \cdot t_{j}$.
	Since  each $t_{j}$ is compatible with $p(x)$ then $t_{j}^{-1}p(x) = p(x)t_{j}t_{j}^{-1}$, hence
	\[
		p(x) \leq \bigvee_{j \in J} t_{j}^{-1}p(x)t_{j} = \bigvee_{j \in J} p(x)t_{j} \leq \bigvee_{j \in J} t_{j}
	.\]
\end{proof}

\begin{lem} \label{lem: join of}
	Every element of  $X$ is a join of finite elements.
\end{lem}

\begin{proof}
	Since $S$ is coherent every idempotent is the join of finite idempotents. Let $x \in X$ then $p(x) = \bigvee_{i \in  I} e_{i}$.
	Then, $x \cdot p(x) = x \cdot \bigvee_{i \in  I} e_{i} = \bigvee_{i \in  I} x \cdot e_{i}$.
	Moreover, $p(x \cdot e_{i}) = p(x)e_{i} = e_{i}$ for all $i \in I$. So, by \Cref{lem: px finite}, all $x \cdot e_{i}$ are finite elements of $X$.
\end{proof}

\begin{lem}
	Let $S$ be a coherent pseudogroup. Then,
	 $\mathcal{K}\colon \catnamed{S}{sheaf} \to \catnamed{K(S)}{Ksheaf}$ is a functor sending objects
	$(X,p)$ to $(\mathcal{K}(X),p)$, and morphisms $\alpha\colon (X,p) \to (Y,q)$ to the restriction
	$ \alpha|_{\mathcal{K}(X)}\colon (\mathcal{K}(X),p) \to (\mathcal{K}(Y),q)$.
\end{lem}

\begin{proof}
	First we prove that $(\mathcal{K}(X),p)$ is a compact sheaf action of $K(S)$.
	By \Cref{lem: px finite}, the map $p\colon K(X) \to E(K(S))$ is well-defined.
	Suppose that $x \in K(X)$ and $s \in K(S)$. Then, $p(x) \in K(S)$ and, by $S$ being coherent,
	$K(S)$ is an inverse subsemigroup so
	$p(x \cdot s) = s^{-1}p(x)s \in K(S)$. By \Cref{lem: px finite}, $x \cdot s \in K(X)$. Therefore,  the action is well-defined.
	The fact that $K(X)$ is a compact sheaf follows from the finite join of finite elements being a finite element.

	Let $\alpha\colon (X,p) \to (Y,q)$ be a morphism in \catnamed{S}{sheaf}, we claim the image of finite element under $\alpha$ is a finite element.
	Let $x \in K(X)$, then $p(x) = q \alpha(x)$ is finite and so, by \Cref{lem: px finite},
	$\alpha(x)$ is finite. Hence, the restriction of $\alpha$ to $\mathcal{K}(X)$ defines a morphism in \catnamed{K(S)}{Ksheaf}.
	It now follows that $\mathcal{K}$ is a functor.
\end{proof}

Let $T$ be a distributive inverse semigroup and $(X,p)$ a compact sheaf action of $T$.
Recall from \Cref{section: pseudo mod} that $\mathcal{R}(X)$ denotes the set of all right ideals of $X$.
We define $\mathcal{R}^{a}(X) \subseteq \mathcal{R}(X)$ to be the
set of all \emph{additive (right) ideals} in $X$, that is $A \in \mathcal{R}(X)$ such that $x \vee y \in A$ for any
$x,y \in A$.
For each $A \in \mathcal{R}^a(X)$ denote by $\mathcal{R}^a(p)(A)$ the full image of $A$ under $p$, and for any $I \in I(T)$ 
denote $A \cdot I = \{ x \cdot t : x \in A, t \in I \}$.
For each morphism $\alpha\colon (X,p) \to (Y,q)$ in \catnamed{T}{Ksheaf} and $A \in \mathcal{R}^{a}(X)$, denote
the full image of $A$ under $\alpha $ by $\mathcal{R}^{a}(\alpha)(A)$.

\begin{lem}
	Let $T$ be a distributive inverse semigroup. Then, $\mathcal{R}^a\colon \catnamed{T}{Ksheaf} \to \catnamed{I(T)}{sheaf}$ 
	is a functor sending objects
	$(X,p)$ to $(\mathcal{R}^{a}(X),\mathcal{R}^{a}(p))$, and morphisms $\alpha\colon (X,p) \to (Y,q)$ to 
	$ \mathcal{R}^{a}(\alpha)\colon (\mathcal{R}^{a}(X),\mathcal{R}^{a}(p)) \to (\mathcal{R}^{a}(Y),\mathcal{R}^{a}(q))$.
\end{lem}

\begin{proof}
	Start by showing that $( \mathcal{R}^a(X), \mathcal{R}^a(p))$ is in \catnamed{I(T)}{sheaf} with action defined by $A \cdot I$.
	First check that $\mathcal{R}^a(p)(A) \in I(T)$ for any $A \in \mathcal{R}^a(X)$.
	Let $e \leq p(y)$ with $y \in A$ it follows that
	$e = p(y)e = p(y \cdot e) \in p(A)$, by $A$ being an order-ideal, hence $p(A)$ is an order-ideal.
  	Let $ \{x_{i}: i \in I\}$ be a finite subset of $A$ then
	their join exists and
	\[
		p(\bigvee_{i \in  I} x_{i}) = \bigvee_{i \in  I} p(x_{i}) \in \mathcal{R}^a(p)(A)
	.\]
	Hence, $\mathcal{R}^a(p)(A)$ is closed under finite joins and the function $\mathcal{R}^{a}(p)\colon \mathcal{R}^a(X) \to E(I(T))$ is well-defined.
	We must now check that $\mathcal{R}^a(X)$ is closed under the action, we claim that
	$A \cdot I \in \mathcal{R}^a(X)$ for any $A \in \mathcal{R}^a(X)$ and $I \in I(T)$.
	Suppose $y \leq x \cdot s$ with $x \cdot s \in A \cdot I$. Then, $y=x \cdot sp(y)$ and, since $I$ is an order-ideal, $sp(y) \leq s$ implies that
	$s p(y) \in I$ so $y \in A \cdot I$.
	Take $x \cdot s,y \cdot t \in A \cdot I$. Then, $x,y \in A$ are right compatible and $s,t \in I $ are compatible. Hence, using that
	$s \mt t = ss^{-1}t = ts^{-1}s$, it follows that
\[
	(x \cdot s) \cdot p(y \cdot t) = x \cdot st^{-1}p(y)t = x \cdot p(y)ts^{-1}s = y \cdot ts^{-1}p(x)s = 
	(y \cdot t) \cdot p(x \cdot s)
.\]
	Let $ \{x_{k} \cdot s_{k}: k \in K\} \subseteq A \cdot I$
	be a finite subset. Then, $ \bigvee_{k \in K} x_{k } \in A$ and $\bigvee_{k \in K} s_{k} \in I$ and
	\[
		\bigvee_{k \in  I} x_{k }\cdot s_{k} \leq \bigvee_{j,k \in K} x_{k } \cdot s_{j } = (\bigvee_{k \in K}  x_{k} ) \cdot (\bigvee_{j \in K}  s_{k}).
	\]
	Hence, since $A \cdot I$ is an order-ideal, $\bigvee_{k \in I } x_{k} \cdot s_{k}$ is in $A \cdot I$. This concludes
	the claim that $A \cdot I \in \mathcal{R}^a(X)$.
	The fact that $(A \cdot I) \cdot J = A \cdot IJ $ follows immediately from $(x \cdot s) \cdot t = x \cdot st$.
	Moreover, note that $p(A \cdot I) \subseteq I^{-1} p(A) I $ by $p(x \cdot s) = s^{-1}p(x)s$.
	The reverse inclusion holds by \Cref{lem: meet p}, since if $s,t \in I$ then $s \wedge t \in I$ 
	and $s^{-1}p(x)t = p(x \cdot (s \wedge t))$.
	Therefore, $(\mathcal{R}^a(X),\mathcal{R}^a(p))$ is a supported action of $I(T)$, it is only left to show it is a sheaf.
	
	Suppose that $A_{i}$ for $i \in I$ is a family of compatible elements  in $\mathcal{R}^{a}(X)$. Consider their union $A = \bigcup_{i \in  I} A_{i}$ this
	is an order-ideal of $X$. Take $a,b \in A$, without loss of generality we can assume
	$a \in A_1$ and $b \in A_2$. Since $A_1$ and $A_2$ are compatible then $A_1 \cdot \mathcal{R}^a(p)(A_2) = A_2 \cdot \mathcal{R}^a(p)(A_1)$
	and $a \cdot p(b) = b' \cdot p(a')$ where $a' \in A_1$ and $b' \in A_2$. Since $b$ and $b'$ are compatible and
	$p(a)p(b) = p(b')p(a')$ then
	\[
		a \cdot p(b) = b' \cdot p(a')p(b) =b \cdot p(b')p(a') = b \cdot p(a)
	.\]
	Hence, all elements in $A$ are pairwise compatible. By $A^{\vee }$ we denote set of all finite joins of elements in $A$,
	this is an additive order-ideal of $X$ and is the smallest one containing $A$. Therefore, $A^{\vee } = \bigvee_{i \in  I} A_{i}$.

	Now suppose that 
	$\alpha\colon (X,p) \to (Y,q)$ is a morphism in \catnamed{T}{Ksheaf}. 
	We claim that $\mathcal{R}^a(\alpha)(A)$ is an additive order-ideal.
	Let  $y \in \alpha(x)$ for $x \in A$ then $y = \alpha(x) \cdot q(y) = \alpha(x \cdot q(y)) \in \mathcal{R}^a(\alpha)(A)$.
	By \Cref{lem: morphism properties} all elements in $\mathcal{R}^a(\alpha)(A)$ are pairwise compatible, and
	$\alpha $ preserves  finite compatible joins. Hence, $\mathcal{R}^a(\alpha)(A) \in \mathcal{R}^a(Y)$.
	Therefore, $\mathcal{R}^a(\alpha)\colon \mathcal{R}^a(X) \to \mathcal{R}^a(Y)$ is a well-defined function
	and it follows immediately that it satisfies (SM1) and (SM2) so it is a morphism of 
	\catnamed{I(T)}{sheaf}.
	It then follows that $\mathcal{R}^a$ defines a functor.
\end{proof}

\begin{rem}
	In \Cref{lem: uni comp} every supported action of a pseudogroup can be universally
	completed to a sheaf action by taking all ideals.
	The functor $\mathcal{R}^a$ is then the compact version of this.
\end{rem}

We now prove that $\mathcal{R}^a$ and $i^{\ast}\mathcal{K}$ form an adjoint equivalence of categories by constructing a unit and
counit, and showing they are natural isomorphisms. Following \cite[Prop. 3.5]{LawsonLenzPseudo} we get the following.

\begin{lem} \label{lem: finite elements}
	Let $T$ be a distributive inverse semigroup and $(X,p)$ be in \catnamed{T}{Ksheaf}. Then,
	the finite elements of $\mathcal{R}^a(X)$ are $x^{\downarrow}$ for all $x \in X$.
\end{lem}

\begin{proof}
	We use the fact from \cite{LawsonLenzPseudo} that the finite elements of $I(T)$ are the principal order-ideals.
	Note that $I(p)(x^{\downarrow}) = p(x)^{\downarrow}$, a finite element of $I(T)$. Therefore, by \Cref{lem: px finite},
	 $x^{\downarrow}$ is a finite element. Now suppose that $A \in \mathcal{R}^a(X)$ is a finite element. Then, by
	 \Cref{lem: px finite}, $I(p)(A) = p(y)^{\downarrow}$ for some $y \in A$.
	 Let $x \in A$. Since $p(x) \leq p(y)$ and $y$ is compatible with $x$ we find
	 \[
	 	x = x \cdot p(x) = x \cdot p(y) = y \cdot p(x) \leq y
	 .\]
	 Hence, $A = y^{\downarrow}$.
\end{proof}

\begin{defn}[Unit]
	Let $T$ be a distributive inverse semigroup. For each $(X,p)$ in \catnamed{T}{Ksheaf}
	define the unit map $\mu_{X}\colon X \to  i^{\ast}\mathcal{K}(\mathcal{R}^a(X))$ by
	$x \mapsto (x^{\downarrow}, p(x))$.
\end{defn}

We prove that the collection of $\mu_{X}$ defines a natural isomorphism.

\begin{prop}
	Let $T$ be a distributive inverse semigroup. Then, $\mu $ defines a natural isomorphism from
	the identity to  $i^{\ast}\mathcal{K} \mathcal{R}^{a}$.
\end{prop}

\begin{proof}
	By \Cref{lem: finite elements},
	$\mathcal{K}(\mathcal{R}^a(X))$ is the set of all $x^{\downarrow}$, for $x \in X$.
	Moreover, since $\mathcal{R}^a(p)(x^{\downarrow}) = p(x)^{\downarrow}$ for all $x \in X$, $\mu_{X}$ is a well-defined function.
	By definition $\mu_{X}$ satisfies (SM1), and since
	\[
		(x^{\downarrow},p(x))\cdot s = (x^{\downarrow} \cdot s^{\downarrow}, s^{-1}p(x)s) = ((x \cdot s)^{\downarrow}, p(x \cdot s))
	\]
	it satisfies (SM2). This verifies that $\mu_{X}$ is a morphism in \catnamed{T}{Ksheaf}.
	Naturality follows from the fact that $ \alpha(x)^{\downarrow} = \alpha(x^{\downarrow})$ for any morphism $\alpha$. 
	Hence, $\mu_{X}$ is a natural transformation. Note that injectivity is immediate since $x^{\downarrow} = y^{\downarrow}$ implies $x=y$.
	Surjectivity follows from \Cref{lem: finite elements}.
\end{proof}

\begin{defn}[Counit]
	Let $T$ be a distributive inverse semigroup. For each $(Y,q)$ in $I(T)$--\catname{sheaf},
	define the counit map $\omega_{Y}\colon \mathcal{R}^a(i^{\ast}\mathcal{K}(Y)) \to Y$ by
	\[
		\omega_{Y}(A) = \bigvee \{y : (y,e) \in A \subseteq i^{\ast} \mathcal{K}(Y) 
		\}
	.\]
\end{defn}

We prove that the collection of $\omega_{Y}$ defines a natural isomorphism.

\begin{prop} \label{prop: sheaf iso}
	Let $T$ be a distributive inverse semigroup. Then, $\omega$ defines a natural isomorphism from
	$\mathcal{R}^ai^{\ast}\mathcal{K}$ to the identity.  		
\end{prop}

\begin{proof}
	To show that $\omega_{Y} $ is a well-defined function, since all compatible joins exist in $Y$,
	it comes down to showing that the set on which we take the join is compatible.
	By \Cref{prop: direct-image}, this is equivalent to $A$ being compatible, which is true by assumption and so the
	join exists.
	We check that (SM1) holds for $\omega_{Y}$. That is, $Ii^{\ast}q(A) = q \omega_{Y}(A)$
	for all $A \in \mathcal{R}^a(i^{\ast}\mathcal{K}(Y))$. This equality is equivalent to
	\[
		\{e : (y,e) \in A\} = \bigvee_{(y,e) \in A} q(y) 	.\]
	One inclusion is immediate so we only show the other.
	Let
	\[
		f \in \bigvee_{(y,e) \in A} q(y) = \bigvee_{(y,e) \in A} e^{\downarrow} = (\bigcup_{(y,e) \in A} e^{\downarrow})^{\vee}.
	\]
	Then, $f = \bigvee_{i=1}^{n} f_{i}$ where
	each $f_{i} \leq e_{i}$ for some
	$(y_{i},e_{i}) \in A$ and hence
	 $\bigvee_{i=1}^{n} (y_{i}, e_{i}) = (\bigvee_{i=1}^{n} y_{i}, \bigvee_{i=1}^{n} e_{i}) \in A$. Since
	$A$ is downward-closed and $f \leq \bigvee_{i =1}^{n} e_{i}$ then
	\[
	( (\bigvee_{i=1}^{n} y_{i})\cdot i(f), f) = 	(\bigvee_{i \in 1}^{n}y_{i}, \bigvee_{i=1}^{n} e_{i}) \cdot f  \in A
	.\]
	Hence, $f \in \{e : (y,e) \in A\}$ and (SM1) holds. Now checking that (SM2) holds:
	Let $A \in \mathcal{R}^a(i^{\ast}\mathcal{K}(Y)) $ and $I \in I(T)$. Then,
	\[
		\omega_{Y}(A \cdot I) = \omega_{Y}( \{ (y,e) \cdot t : (y,e) \in A , t \in I\} ) = 
		\bigvee_{(y,e) \in A, t \in I} y \cdot t^{\downarrow }.
	\]
	Since all $t \in I $ are compatible then all $i(t) = t^{\downarrow}$ are compatible in $I(T)$, hence, by \Cref{prop: properties of sheaf},
\[
	\bigvee_{(y,e) \in A, t \in I} y \cdot t^{\downarrow } 
		= \bigvee_{(y,e) \in A} y \cdot \bigvee_{t \in I} t^{\downarrow } 
		= \omega_{Y}(A) \cdot I
.\]

	To show that $\omega_{Y}$ is surjective, let $y \in Y $ and recall that,
	by \Cref{lem: join of}, this is a join of finite elements $y = \bigvee_{i \in  I} x_{i}$. Since each $x_{i }\in \mathcal{K}(Y)$ then
	$q(x_{i}) \in E(K(I(T))$ by \Cref{lem: px finite}. Hence,  $q(x_{i}) = e_{i}^{\downarrow}$ for some $e_{i} \in E(T)$ and $(x_{i}, e_{i}) \in i^{\ast}\mathcal{K}(Y)$.
	Then, $(x_{i},e_{i})^{\downarrow}$ are all in $\mathcal{R}^a(i^{\ast}\mathcal{K}(Y))$ and since all $x_{i}$ are pairwise compatible then all $(x_{i},e_{i})$ are compatible
	and the ideals $(x_{i}, e_{i})^{\downarrow}$ are compatible.
	Therefore, the join $A = \bigvee_{i \in  I} (x_{i}, e_{i})^{\downarrow}$ exists and $y = \omega_{Y}(A)$.

	To show injectivity suppose $\omega_{Y}(A) = \omega_{Y}(B)$ and let $(y,e) \in A$. Then, $y \leq \omega_{Y}(B)$ and hence, since
	$y $ is a finite element, $y \leq \bigvee_{i \in  I} x_{i}$ for some finite $I$ where $(x_{i}, e_{i}) \in B$.
	Moreover, since $I$ is finite,
	\[
		e^{\downarrow} = q(y) \leq \bigvee_{i \in  I} q(x_{i}) = (\bigvee_{i \in  I} e_{i})^{\downarrow}.
	\]
	and in particular $e \leq \bigvee_{i \in  I} e_{i}$.
	Since,
	 $B$ is closed under finite joins,
	 \[
		 (y,e) \leq (\bigvee_{i \in  I} x_{i}, \bigvee_{i \in  I} e_{i}) = \bigvee_{i \in  I} (x_{i}, e_{i}) \in B.
	 \]
	Hence,  $A \subseteq B$. The reverse inclusion is proved similarly and hence $\omega_{Y}$ is bijective.
	Note that naturality holds simply because morphisms of sheaves preserve compatible joins.
\end{proof}

\begin{thm} \label{thm: comp sheaves}
	Let $T$ be a distributive inverse semigroup. Then, the functors $\mathcal{R}^a$ and $i^{\ast}\mathcal{K}$ form an adjoint
	equivalence between the categories \catnamed{T}{Ksheaf} and \catnamed{I(T)}{sheaf}.
\end{thm}

\begin{proof}
	It is enough to prove that the natural isomorphisms $ \mu $ and $\omega $ form the triangle identities of an adjunction.
	That is, for any $(X,p) $ in \catnamed{T}{Ksheaf} and $(Y,q)$ in \catnamed{I(T)}{sheaf}
	\[
		\omega_{\mathcal{R}^a(X)} \circ \mathcal{R}^a(\mu_{X}) = \id_{\mathcal{R}^a(X)} \mbox{ and } 
		i^{\ast}\mathcal{K}(\omega_{Y}) \circ \mu_{i^{\ast} \mathcal{K}(Y)} = \id_{i^{\ast} \mathcal{K}(Y)}
	.\]
	Let, 
	$A \in \mathcal{R}^a(X)$. Then, $\mathcal{R}^a( \mu_{X})(A) = \{ (x^{\downarrow}, p(x)) : x \in A\}$ 
	hence  $ \omega_{\mathcal{R}^a(X)} \circ \mathcal{R}^a(\mu_{X})(A) = \bigvee \{x^{\downarrow}: x \in A\} = A$.
	Now let $(y,e) \in i^{\ast} \mathcal{K}(Y)$. Then,
	$ \mu_{i^{\ast} \mathcal{K}(Y)}(y,e) = ((y,e)^{\downarrow}, e)$ and
	since $ \omega_{Y}( (y,e)^{\downarrow}) = y$ 
	it follows that $ i^{\ast} \mathcal{K}( \omega_{Y}) \circ \mu_{i^{\ast}\mathcal{K}(Y)}(y,e) = (y,e)$.

\end{proof}

\begin{cor} \label{lem: K equiv}
	Since $i^{\ast}$ is an equivalence of categories, then the pair
	$K$ and $I i^{\ast}$ forms an equivalence of categories between \catnamed{I(T)}{sheaf} and \catnamed{K(I(T))}{Ksheaf}.
\end{cor}

Following \cite{LawsonLenzPseudo}, for a distributive inverse semigroup $T$ denote the groupoid of prime filters 
of $T$ by $G_{P}(T)$.

\begin{thm} \label{thm: coherent equiv}
	Let $T$ be a  distributive inverse semigroup. Then, the following categories are all equivalent:
	\begin{enumerate}
		\item  \catnamed{T}{Ksheaf}
	\item  \catnamed{I(T)}{sheaf}
	\item \catnamed{G(I(T))}{espace}
	\item \catnamed{G_P(T)}{espace}
	\end{enumerate}
Let $S$ be a coherent pseudogroup. Then, the following categories are equivalent:
	\begin{enumerate}
		\item  
	\catnamed{S}{sheaf} 
\item \catnamed{K(S)}{Ksheaf}
\item \catnamed{G(S)}{espace}
\item \catnamed{G_P(K(S))}{espace}
	\end{enumerate}

\end{thm}

\begin{proof}
	By \Cref{thm: comp sheaves} \catnamed{T}{Ksheaf} is equivalent to \catnamed{I(T)}{sheaf}. Since $I(T)$ is spatial 
	by \cite[Prop. 3.12]{LawsonLenzPseudo}, then by
	\Cref{cor: espace iso} \catnamed{I(T)}{sheaf} is equivalent to \catnamed{G(I(T))}{espace}.
	Lastly by \cite[Prop. 3.19]{LawsonLenzPseudo} the groupoid of prime filters $G_{p}(T)$ is isomorphic to $G(I(T))$ and therefore
	\catnamed{G_P(T)}{espace} is equivalent to \catnamed{G(I(T))}{espace} by \Cref{prop: groupoid induced}.

	To get the second group of equivalences, recall that
for a coherent pseudogroup $S$ the inverse subsemigroup $K(S)$ is a distributive inverse semigroup and $S \cong I(K(S))$, \cite[Proposition 3.5]{LawsonLenzPseudo}.
By direct-image, this isomorphism induces an equivalence of categories between
\catnamed{S}{sheaf}  and \catnamed{I(K(S))}{sheaf}. Hence, in the previous list of equivalences we can replace $T$ by $K(S)$ and $I(T)$ by
$S$.
\end{proof}

Recall from \cite{LawsonLenzPseudo} that an étale groupoid $G$ is \emph{coherent} if it satisfies the three conditions:
\begin{enumerate}
	\item The set $KB(G)$ forms a basis for the topology of $G$.
	\item The set $KB(G)$ is closed under subset multiplication.
	\item The étale groupoid $G$ is sober.
\end{enumerate}
Moreover, by \cite[Lemma 3.14]{LawsonLenzPseudo} if $G$ is coherent then $B(G)$
is a coherent pseudogroup and $KB(G)$ is a distributive inverse semigroup.

\begin{thm}
	Let $G$ be a coherent étale groupoid. Then, the following categories are equivalent.
	\begin{enumerate}
		\item 
			\catnamed{G}{espace}
		\item 
			\catnamed{B(G)}{sheaf}
		\item 
			\catnamed{KB(G)}{Ksheaf}
	\end{enumerate}
\end{thm}

\begin{proof}
	Since $G$ is coherent then $G$ is sober and, by \Cref{cor: espace iso}, 
	\catnamed{G}{espace} is equivalent to \catnamed{B(G)}{sheaf}. Moreover, since
	$G$ is coherent then $B(G)$ is coherent. Therefore, by \Cref{thm: coherent equiv},
	\catnamed{B(G)}{sheaf} is equivalent to \catnamed{KB(G)}{Ksheaf}.
\end{proof}

\printbibliography

\textbf{Acknowledgements.}
I would like to thank my supervisor Mark Lawson for sharing his expertise with me. I am grateful to Isky Mathews for 
helpful conversations on category theory while preparing this paper.
This work was supported by the UKRI Centre for Doctoral Training in Algebra, Geometry and
Quantum Fields (AGQ), Grant Number EP/Y035232/1.

\textbf{AI statement.}
The author did not use any generative AI tools in proving any results. The only use of AI tools was for 
finding references and proof-reading this manuscript.

\end{document}